\documentclass{amsart}
\usepackage[a4paper,scale=0.72]{geometry}
\usepackage{amssymb}
\usepackage[colorlinks=true]{hyperref}
\usepackage{enumitem}
\usepackage{tikz}
\usetikzlibrary{arrows.meta,calc}
\definecolor{phaseblue}{RGB}{37,91,145}
\definecolor{phaseorange}{RGB}{185,88,25}
\hypersetup{
  pdftitle={Sharp Ramsey bounds and edge distribution in random Cayley graphs on finite abelian groups},
  pdfauthor={Qilong Li},
  pdfsubject={Random Cayley graphs on finite abelian groups}
}

\newtheorem{theorem}{Theorem}[section]
\newtheorem{lemma}[theorem]{Lemma}
\newtheorem{corollary}[theorem]{Corollary}

\newtheorem{proposition}[theorem]{Proposition}
\newtheorem{conjecture}[theorem]{Conjecture}
\theoremstyle{definition}
\newtheorem{definition}[theorem]{Definition}
\newtheorem{example}[theorem]{Example}
\numberwithin{equation}{section}

\newcommand{\step}[1]{\par\medskip\noindent\textit{#1}\enspace\ignorespaces}
\newcommand{\eps}{\varepsilon}
\newcommand{\Z}{\mathbb Z}
\newcommand{\Q}{\mathbb Q}
\newcommand{\R}{\mathbb R}
\newcommand{\C}{\mathbb C}
\newcommand{\F}{\mathbb F}
\newcommand{\T}{\mathbb T}
\newcommand{\E}{\mathbb E}
\newcommand{\Prob}{\mathbb P}
\newcommand{\one}{\mathbf{1}}
\newcommand{\ind}[1]{\one_{\{#1\}}}
\newcommand{\cA}{\mathcal A}
\newcommand{\cC}{\mathcal C}
\newcommand{\cD}{\mathcal D}
\newcommand{\cF}{\mathcal F}
\newcommand{\cH}{\mathcal H}
\newcommand{\cL}{\mathcal L}
\newcommand{\cP}{\mathcal P}
\newcommand{\cT}{\mathcal T}
\newcommand{\cX}{\mathcal X}
\newcommand{\norm}[1]{\left\lVert #1\right\rVert}
\newcommand{\trans}{^{\mathsf T}}
\DeclareMathOperator{\Hom}{Hom}
\DeclareMathOperator{\Tor}{Tor}
\DeclareMathOperator{\rank}{rank}
\DeclareMathOperator{\tr}{tr}
\DeclareMathOperator{\Cay}{Cay}
\DeclareMathOperator{\Bin}{Bin}

\begin{document}

\title[Random Cayley graphs on abelian groups]{Sharp Ramsey bounds and edge distribution in random Cayley graphs on finite abelian groups}
\author{Qilong Li}
\address{College of Science, National University of Defense Technology, 410073 Changsha, China}
\email[Q. Li]{li.qilong@outlook.com}

\begin{abstract}
	Let $G$ be a finite abelian group of order $N$ and generator rank $r$. For $0<p<1$, let $\Gamma_p$ be the random Cayley graph obtained by including each inversion orbit in $G\setminus\{0\}$ independently with probability $p$. If $r=o(\log N/\log\log N)$, we prove that, with high probability, both the clique and independence numbers of $\Gamma_{1/2}$ are $(2+o(1))\log_2 N$. Under the same rank condition,
	\[
	\alpha(\Gamma_p)=(2+o(1))\frac{\log N}{-\log(1-p)}
	\]
	with high probability whenever $0<p\le1/2$ and $p(\log N)^2/(\log\log N)^6\to\infty$.
	
	For arbitrary generator rank and fixed $0<\eps<1/2$, with probability $1-O(N^{-3})$, every pair of disjoint sets $A,B\subseteq G$ satisfying
	\[
	\min\{|A|,|B|\}\ge C_\eps\bigl(\log N+r\log(2r)\bigr)
	\]
	has edge density in $\Gamma_{1/2}$ within $\eps$ of $1/2$. This threshold is optimal up to constant factors in the worst case. We also prove a one-sided discrepancy bound for general $p$ and deduce that a uniformly random Boolean function on $G$ is a one-bit sumset extractor with min-entropy threshold $\log_2\bigl(\log N+r\log(2r)\bigr)+O_\eps(1)$. The proofs combine new estimates for the free rank and torsion of universal ambient groups to obtain uniform counts of difference profiles.
\end{abstract}

\maketitle

\section{Introduction}\label{sec:intro}
Random graphs provide a basic model for understanding the coexistence of randomness and structure. In the Erd\H{o}s--R\'enyi random graph $\Gamma(N,1/2)$, the classical result of Bollob\'as and Erd\H{o}s~\cite{be76} gives
\[
\omega(G(N,1/2))=(2+o(1))\log_2 N
\]
with high probability. Since $\alpha(G)=\omega(\overline G)$ and $\overline{G(N,1/2)}$ has the same distribution as $G(N,1/2)$, the same asymptotic holds for the independence number. Cayley graphs impose translation symmetry on this model. The resulting edge variables are indexed by group differences, so many edges are dependent. This paper studies how much of the Erd\H{o}s--R\'enyi behavior survives in random Cayley graphs on finite abelian groups, where the relevant parameter is the generator rank of the group.

For a finite group $G$ and an inverse-closed set $S\subseteq G\setminus\{0\}$, the \emph{Cayley graph} $\Cay(G,S)$ joins $u$ and $v$ if $u^{-1}v\in S$. Motivated in part by questions in information theory~\cite{ao95}, Alon proposed the following conjecture; see~\cite[Problem~220~(BCC6)]{cameron1995research}.
\begin{conjecture}[Alon]
There is an absolute constant $C>0$ such that every finite group of order at least two admits a $C$-Ramsey Cayley graph.
\end{conjecture}
A graph on $N\ge2$ vertices is called \emph{$C$-Ramsey} if neither a clique nor an independent set has more than $C\log_2 N$ vertices. The probabilistic method gives $C$-Ramsey graphs with $C$ arbitrarily close to $2$ for large $N$. The corresponding question for Cayley graphs has a stronger dependence on the algebraic structure of the underlying group.

One natural approach is to choose $S$ uniformly among the allowed generating sets. For a group of order $N$, the classical upper bound on the clique and independence numbers in this model is $O(\log^2 N)$ with high probability; see~\cite{ao95} and the discussion in~\cite[Section~1.1]{cfpy}. Subsequently, Conlon, Fox, Pham and Yepremyan~\cite[Theorem~1.1]{cfpy} improved the bound to $O(\log N\log\log N)$. This order is actually attained on $\F_2^n$, as Green~\cite[Proposition~27]{green} showed that the clique number is at least $\tfrac14 n\log_2 n$ with high probability. Indeed, a subspace is a clique as soon as all its nonzero elements belong to $S$; the many subspaces of $\F_2^n$ provide opportunities for this to happen.

We study how the number of generators of an abelian group controls this phenomenon. We show that, when the generator rank is $o(\log N/\log\log N)$, the uniform model has the same leading constant as the independent-edge model. For arbitrary generator rank, we determine, up to constant factors in the worst case, the minimum sizes of two disjoint vertex sets required to ensure that their edge density is close to $1/2$.

\subsection{The random model and notation}
Throughout the paper, $G$ denotes a finite abelian group of order $N\ge2$, written additively. Its \emph{generator rank} $r$ is the minimum size of a generating set. Equivalently, $r$ is the number of nontrivial cyclic factors in the invariant-factor decomposition
\[
G\cong C_{n_1}\times\cdots\times C_{n_r},\qquad 2\le n_1\mid n_2\mid\cdots\mid n_r,
\]
where $C_m=\Z/m\Z$. Indeed, the cyclic factors supply $r$ generators, and for any prime $\ell\mid n_1$ the quotient $G/\ell G\cong\F_\ell^r$ requires at least $r$. In particular, we have $2^r\le N$, so $r\le\log_2 N$.

Let $\mathcal O$ be the partition of $G\setminus\{0\}$ into \emph{inversion orbits} $O_x=\{x,-x\}$. An involution gives a singleton orbit. Include each orbit independently with probability $p$, and let $S$ be the union of the chosen orbits. In $\Gamma_p=\Cay(G,S)$, distinct vertices $u,v$ are adjacent precisely when $u-v\in S$. We write $\Gamma=\Gamma_{1/2}$ for the \emph{uniform random Cayley graph}. Its complement has the same distribution.

Write $\omega$ and $\alpha$ for the clique and independence numbers, respectively. A vertex set is \emph{homogeneous} if it is a clique or an independent set, and $h=\max\{\omega,\alpha\}$ denotes the largest size of a homogeneous set.

For subsets $A,B\subseteq G$, define their \emph{difference profile} by
\[
r_{A,B}(x)
:=|\{(u,v)\in A\times B:u-v=x\}|,
\qquad r_A:=r_{A,A}.
\]
Thus $r_{A,B}$ counts ordered representations of differences and satisfies $r_{A+c,B+c}(x)=r_{A,B}(x)$ for all $c,x\in G$. For disjoint $A,B\subseteq G$, let $e_{\Gamma_p}(A,B)$ denote the number of edges between them. Then
\[
e_{\Gamma_p}(A,B)=\sum_{x\in S}r_{A,B}(x).
\]
This identity serves as a bridge between additive structure and random graph behavior.

We use notation
\[
n=\log N,\qquad L_k=\log(2k),\qquad \lambda=-\log(1-p).
\]
Logarithms are natural unless a base is specified. All asymptotic statements refer to $N\to\infty$, and \emph{with high probability} means with probability tending to one. Constants may vary from line to line, and subscripts indicate the parameters on which they may depend.

\subsection{Main results}
Our first theorem determines the leading constant for homogeneous sets in uniform random Cayley graphs.
\begin{theorem}[Sharp Ramsey bound]\label{thm:ramsey}
If $r=o(n/\log n)$, then with high probability
\begin{equation*}
\omega(\Gamma)=(2+o(1))\log_2 N,\qquad \alpha(\Gamma)=(2+o(1))\log_2 N.
\end{equation*}
In particular, this holds uniformly for every fixed upper bound on $r$.
\end{theorem}

Our second theorem concerns all disjoint pairs of sets, with no restriction on the generator rank. For comparison, we recall that Konyagin and Shkredov~\cite{ks} obtained corresponding results for Cayley sum graphs, with thresholds $|A|\gg\log N(\log\log N)^2$ and $|B|\gg\log N(\log\log N)^{10}$. See also \cite[Section~5]{cfpy} for discussions on uniform edge distribution and its extractor interpretation at the scale $\log N(\log\log N)^C$ for general finite groups, where $C$ is an unspecified constant.
\begin{theorem}[Uniform edge distribution]\label{thm:distribution}
For every $\eps>0$ there exists $C_\eps$ such that, with probability $1-O(N^{-3})$,
\begin{equation}\label{eq:edge}
\left|\frac{e_\Gamma(A,B)}{|A||B|}-\frac12\right|\le\eps
\end{equation}
simultaneously for all disjoint $A,B\subseteq G$ with
\begin{equation}\label{eq:edgethreshold}
\min\{|A|,|B|\}\ge C_\eps\bigl(n+r\log(2n)\bigr).
\end{equation}
The expression $n+r\log(2n)$ can equivalently be replaced by $n+r\log(2r)$, with a change of constant.
\end{theorem}

To see the Ramsey consequence of Theorem \ref{thm:distribution}, take $\eps=1/4$ and $k=\lceil C_{1/4}(n+r\log(2n))\rceil$. Then a homogeneous set of size $2k$ would split into two $k$-sets of edge density zero or one, which contradicts~\eqref{eq:edge}. Thus, with probability $1-O(N^{-3})$,
\begin{equation}\label{eq:homogeneous}
h(\Gamma)<2k=O\bigl(n+r\log(2r)\bigr).
\end{equation}
This bound also gives the following existence result for Ramsey Cayley graphs.
\begin{corollary}\label{cor:existence}
For each fixed $B>0$, there is a constant $C_B$ such that every finite abelian group of order $N\ge2$ and generator rank $r\le Bn/\log n$ admits a $C_B$-Ramsey Cayley graph.
\end{corollary}

We next consider sparse random models, where the probability $p$ tends to zero. Here the parameter $\lambda=-\log(1-p)$ enters because the probability that $m$ specified inversion orbits are all absent equals $\mathrm{e}^{-\lambda m}$.
\begin{theorem}\label{thm:sparse}
Let $0<p\leq1/2$, and suppose that
\begin{equation}\label{eq:sparsehyp}
r=o(n/\log n),\qquad \frac{pn^2}{(\log n)^6}\longrightarrow\infty.
\end{equation}
Then with high probability
\[
\alpha(\Gamma_p)=(2+o(1))\frac{n}{\lambda}.
\]
\end{theorem}

For general $p$, we establish the following one-sided discrepancy bound on the edge density between sufficiently large disjoint vertex sets. In the uniform model, symmetry under complementation yields the two-sided bound in Theorem~\ref{thm:distribution}. The same result also gives an upper bound on the independence number at arbitrary generator rank.
\begin{theorem}[Relative lower discrepancy]\label{thm:lowerdisc}
Given $0<\eps<1$, there exists $C_\eps$ such that the following holds. Let $0<p<1$, and let $k$ be an integer with $2\le k\le N$ satisfying
\begin{equation}\label{eq:disccondition}
pk\ge C_\eps\bigl(n+rL_k+k^{1/3}L_k^2\bigr).
\end{equation}
With probability $1-O(N^{-3})$, every pair of disjoint $k$-element sets $A,B\subseteq G$ satisfies
\[
e_{\Gamma_p}(A,B)\ge (1-\eps)pk^2.
\]
\end{theorem}
Theorem~\ref{thm:distribution} follows from Theorem~\ref{thm:lowerdisc} by complementation and averaging. Another consequence is the following upper bound on the independence number, which is valid for all $0<p\le1/2$. The proofs of both deductions are given in Section~\ref{sec:disc}.
\begin{corollary}\label{cor:globalsparse}
Let $0<p\le1/2$ and $L_0=\log(2n/p)$. With high probability
\begin{equation*}
\alpha(\Gamma_p)\ll \frac{n+rL_0}{p}+\frac{L_0^3}{p^{3/2}}.
\end{equation*}
\end{corollary}
The leading constants in Theorems~\ref{thm:ramsey} and~\ref{thm:sparse} are sharp, as shown by the matching second-moment lower bound in Theorem~\ref{thm:sharplower}. The rank dependence in Theorem~\ref{thm:distribution} and~\eqref{eq:homogeneous} is also sharp in the worst case. Indeed, for $G=\F_2^s\times C_m$ with $m$ odd, we show in Section~\ref{sec:rank} that, with high probability,
\[
\omega(\Gamma),\alpha(\Gamma)
\asymp n+r\log(2r).
\]
Splitting a homogeneous set into two nearly equal parts gives the corresponding lower bound for the threshold in Theorem~\ref{thm:distribution}. In particular, $r=O(n/\log n)$ is the largest rank scale on which the uniform random model guarantees logarithmic homogeneous sets over all finite abelian groups.

We also obtain a consequence for random sumset extractors. For fixed $0<\eps<1/2$, a uniformly random function $f:G\to\{0,1\}$ satisfies, with probability $1-O(N^{-3})$,
\[
\left|\Prob(f(X+Y)=1)-\frac12\right|\le\eps
\]
for all independent $G$-valued random variables $X,Y$ whose point masses are at most $2^{-h}$, where
\[
h=\log_2\bigl(n+r\log(2r)\bigr)+O_\eps(1).
\]
Thus $f$ is a one-bit sumset extractor at this min-entropy threshold. The result follows by applying Theorem~\ref{thm:distribution} to $G\times C_3$ and passing from uniform distributions on sets to general sources of bounded point mass. The threshold is optimal up to an additive constant in the worst case among uniformly random Boolean functions. See Corollary~\ref{cor:extractor} and Section~\ref{sec:rank}.

\subsection{Related work}
Conlon et al.\ ~\cite[Theorem~4.6]{cfpy} proved that a group of order $N$ admits a $C$-Ramsey Cayley graph if it has an abelian subgroup $H$ with $|H|>N/(\log N)^{1/1000}$ and $\gcd(|H|,6)=1$. Schildkraut~\cite[Theorem~1.6]{schild} later obtained a $24000$-Ramsey Cayley graph for every group of sufficiently large order $N$ whose largest divisor supported on $\{2,3\}$ is at most $\exp(\exp((\log\log\log N)^{1/3}))$. Very recently, a preprint of Li~\cite{li2026ramseysymmetric} reports a proof for symmetric groups. These results leave groups with substantial $2$- or $3$-primary structure outside the main hypotheses.

The enumeration of finite groups gives an additional reason to regard these primary components as central to the problem. Let $f(m)$ count isomorphism classes of groups of order $m$. For a fixed prime $\ell$, the classical estimate is $\log f(\ell^m)=(2/27+o(1))m^3\log\ell$; see~\cite[Theorem~5.8]{bnv07}. Su and Xia~\cite[Theorem~1.1]{sx26} show that, uniformly for $2^m\le x<2^{m+1}$ as $m\to\infty$,
\[
\sum_{1\le j\le x}f(j)=f(2^m)\bigl(1+O(2^{-cm^2})\bigr)
\]
for some absolute $c>0$. Moreover, they show that all but an $O(2^{-cm^2})$ proportion of these groups have order $2^m$ and nilpotency class two. See also Li and Qiao~\cite{lq26} for related enumeration results. While these enumerations concern finite groups in general, the obstruction relevant to our work arises already in elementary abelian $2$-subgroups.

For the sharp constants it is important to distinguish our model from a \emph{Cayley sum graph}, where $u$ and $v$ are joined when $u+v$ belongs to a random set that need not be symmetric. For cyclic sum graphs, Green~\cite[Theorem~7]{green} proved an $O(\log N)$ clique bound at density $1/2$. Green and Morris~\cite[Theorem~1.2]{gm} later obtained the upper bound $(2+o(1))\log_2 N$ for prime $N$. For sparse sum graphs, Campos, Dahia and Marciano~\cite{cdm} and Nenadov~\cite{nenadov} obtained sharp independence asymptotics in ranges starting at $(\log N)^{-1/80}$ and above $(\log N)^{-1/3+o(1)}$, respectively. Our proofs for differences do not rely on these results.

Green~\cite[Lemmas~10--11 and Section~6]{green} and Prakash~\cite[Proposition~15 and Lemma~16]{prakash} used Freiman isomorphism classes to count sets with small sumsets and difference sets, respectively. We develop a finer framework for counting approximations to difference profiles, based on estimates for the free rank and torsion of universal ambient groups.

Bounds on Freiman dimension in torsion-free abelian groups are classical; see~\cite[Corollary~5.42]{tv}. Our estimates apply to arbitrary abelian groups and use only the differences represented by selected pairs satisfying a minimum-degree condition. When these pairs represent only $O(k)$ distinct differences, our torsion estimate gives a polynomial bound in $k$, whereas the general bound from Schinzel's determinant inequality~\cite{schinzel1978inequality} remains exponential in $k$; see also~\cite[\S20.4]{grynkiewicz2013structural}.

For sparse random Cayley graphs, see~\cite{alon} and \cite[Theorems~4, 11 and 13]{ap}. In particular, Alon and Pham construct small families of subsets of sumsets and difference sets, obtaining an upper bound on the independence number of order $p^{-3/2}$ up to logarithmic factors. Our Fourier-sampling argument is related in spirit, which localizes the approximation to the difference set of a small ambient host and retains the multiplicities recorded by the difference profile.

\subsection{Organization of the paper}
In Sections~\ref{sec:dimension} and~\ref{sec:torsion}, we establish bounds on the free rank and torsion of the universal ambient group associated with a finite set. Section~\ref{sec:hosts} then uses these bounds to construct and count small ambient hosts containing translates of the sets under consideration.

In Section~\ref{sec:profileapproximation}, we develop a uniform approximation theorem for difference profiles, combining Fourier approximation on a host with direct vertex sampling. The subsequent arguments use this theorem in two ways. In Section~\ref{sec:sharp} we select a subset and a multiplicity scale at which the approximation yields a small family of independence certificates. Counting these certificates therefore gives the sharp Ramsey upper bound, and by a weighted second-moment argument we obtain the matching lower bound.

In Section~\ref{sec:cores} we construct minorants of difference profiles across all dyadic multiplicity scales, with a uniform bound on the total mass lost. Section~\ref{sec:disc} then applies concentration to these minorants and derives the edge-distribution, independence and extractor bounds. The final subsection, Section~\ref{sec:rank}, gives examples showing the worst-case sharpness of the rank dependence and the extractor's entropy threshold.

\subsection*{Declaration of AI use}
The author conceived and formulated the Freiman-dimension and torsion estimates in this paper, and originated the strategy of using them to prove the Ramsey bounds. The author also proposed constructing independence certificates based on the popularity of differences across multiplicity scales. Discussions with AI tools suggested the ambient-host constructions and the difference-profile approximations. The author developed these ideas in Sections~\ref{sec:hosts} and \ref{sec:profileapproximation}.

AI tools also suggested using graph Laplacians to prove the Freiman-dimension estimate in Section~\ref{subsec:projection_ineq}. The author developed this approach, which replaced an earlier bound $d_F(A)\le2(|A-A|/|A|-1)$ that the author had established using a rationalized projection-and-fibering argument. Apart from that, AI was used only to assist with drafting and proofreading the manuscript. The author takes full responsibility for the mathematical content of this paper.

\section{Structural bounds for Freiman dimension and difference sets}\label{sec:dimension}
We quantify the additive structure forced by repeated differences through a projection inequality for graph Laplacians. This inequality bounds the free rank of the universal ambient group and ultimately determines the leading constant in our Ramsey upper bound.

\subsection{Freiman maps and the universal ambient group}\label{sec:universal}
We recall the notion of Freiman homomorphisms and isomorphisms, together with the construction of universal ambient groups. For a more comprehensive treatment, we refer to Chapter 5 of~\cite{tv}.
\begin{definition}
Let $H$ and $K$ be abelian groups, let $A\subseteq H$ and $A'\subseteq K$, and let $s\ge1$ be an integer. A map $\phi:A\to A'$ is a \emph{Freiman $s$-homomorphism} if, for all $v_i,v'_i\in A$ (with repetitions allowed),
\[
\sum_{i=1}^s v_i=\sum_{i=1}^s v'_i
\quad\Longrightarrow\quad
\sum_{i=1}^s \phi(v_i)=\sum_{i=1}^s \phi(v'_i).
\]
If, in addition, there is an inverse map $\phi^{-1}:A'\to A$ which is a Freiman $s$-homomorphism, then we call $\phi$ a \emph{Freiman $s$-isomorphism}. The \emph{Freiman $s$-isomorphism class} of $A$ consists of the sets Freiman $s$-isomorphic to $A$.
\end{definition}
\begin{definition}
Let $\Z[A]=\bigoplus_{v\in A}\Z e_v$ be the free abelian group with basis indexed by $A$. For every $s\ge1$, the \emph{Freiman $s$-relation lattice} is
\[
\Lambda_s(A):=\left\langle \sum_{i=1}^s(e_{v_i}-e_{v'_i}):\sum_{i=1}^s v_i=\sum_{i=1}^s v'_i\right\rangle_{\Z},
\]
where all entries $v_i,v'_i$ belong to $A$. The vectors $\sum_{i=1}^s(e_{v_i}-e_{v'_i})$ appearing as generators are called Freiman $s$-relation vectors. The \emph{universal ambient group of order $s$} is $U_s(A):=\Z[A]/\Lambda_s(A)$.
\end{definition}

We use only the above objects of order $s=2$. Since $u+v'=u'+v$ if and only if $u-v=u'-v'$,
\[
\Lambda_2(A)=\big\langle e_u-e_v-e_{u'}+e_{v'}: u,v,u',v'\in A,\ u-v=u'-v'\big\rangle_{\Z}.
\]
Write $\bar e_v$ for the image of $e_v$ in $U_2(A)$. Then, by the definition of $\Lambda_2(A)$, the element
\begin{equation}\label{eq:universal-difference}
	g_x:=\bar e_u-\bar e_v\qquad (x\in A-A,\ u-v=x)
\end{equation}
depends only on $x$. Since the homomorphism from $\Z[A]$ to $H$ defined by $e_v\mapsto v$ vanishes on $\Lambda_2(A)$, it induces a homomorphism $\pi:U_2(A)\to H$ satisfying $\pi(\bar e_v)=v$ and $\pi(g_x)=x$. It follows that the map $v\mapsto\bar e_v$ is injective. Furthermore, we have $\bar e_u+\bar e_v=\bar e_{u'}+\bar e_{v'}$ whenever $u+v=u'+v'$, thus $A$ is Freiman $2$-isomorphic to its image in $U_2(A)$. More generally, for a bijection $\phi:A\to A'$, if we define $\phi_{*}:\Z[A]\to\Z[A']$ by $e_{v}\mapsto e_{\phi(v)}$, then $\phi$ is a Freiman $2$-isomorphism if and only if $\phi_{*}\left(\Lambda_2(A)\right)=\Lambda_2(A')$. In this sense, the Freiman $2$-isomorphism class of $A$ is completely determined by $\Lambda_2(A)$.

Every map $\phi:A\to K$ extends uniquely to a group homomorphism $\widetilde{\phi}:\Z[A]\to K$ by the universal property of free abelian groups. The extension factors through $U_2(A)$ if and only if $\Lambda_2(A)\subseteq\ker\widetilde{\phi}$, or equivalently, if and only if $\phi$ is a Freiman $2$-homomorphism. Thus $\Hom(U_2(A),K)$ is naturally isomorphic to the group of Freiman $2$-homomorphisms from $A$ to $K$ under pointwise addition.

Since translation does not affect additive relations, we count Freiman $2$-homomorphisms up to translation. Fix $o\in A$ and normalize each map $\phi$ by replacing it with $v\mapsto\phi(v)-\phi(o)$. Each translation class then has a unique representative satisfying $\phi(o)=0$. At the level of the universal ambient group, this normalization corresponds to quotienting out the subgroup generated by $\bar e_o$.

\begin{definition}
For a finitely generated abelian group $L$, let
\begin{equation*}
	\Tor L:=\{z\in L:mz=0\text{ for some integer }m\ge1\}
\end{equation*}
denote its torsion subgroup and let $\rank L$ denote its free rank. The \emph{Freiman dimension} of $A$ is $d_F(A):=\rank U_2(A)-1$. For $o\in A$, the \emph{normalized universal ambient group} is $U_{2,o}(A):=U_2(A)/\langle\bar e_o\rangle$.
\end{definition}

Since the coordinate sum vanishes on $\Lambda_2(A)$, it induces a homomorphism $\sigma:U_2(A)\to\Z$ with $\sigma(\bar e_o)=1$. Thus $U_2(A)=\Z\bar e_o\oplus\ker\sigma$, and the quotient map identifies $\ker\sigma$ with $U_{2,o}(A)$. By the fundamental structure theorem for finitely generated abelian groups,
\begin{equation*}
U_2(A)\cong\Z\oplus U_{2,o}(A),\qquad U_{2,o}(A)\cong\Z^{d_F(A)}\oplus\Tor U_2(A).
\end{equation*}
In particular $d_F(A)=|A|-1-\rank\Lambda_2(A)$.

Now we specialize to the target group $K=G$. Recall that $G$ has order $N$ and invariant-factor decomposition $G\cong C_{n_1}\times\cdots\times C_{n_r}$. Each free generator of $U_{2,o}(A)$ has $N$ possible images in $G$. A homomorphism $C_q\to C_m$ is determined by the image of a generator, which can be any of the $\gcd(m,q)$ elements annihilated by $q$. Writing $\Tor U_2(A)\cong\bigoplus_{j=1}^s C_{q_j}$, we therefore obtain
\begin{equation}\label{eq:homcount}
	|\Hom(U_{2,o}(A),G)|
	=N^{d_F(A)}
	\prod_{i=1}^r\prod_{j=1}^s\gcd(n_i,q_j)
	\le N^{d_F(A)}|\Tor U_2(A)|^r.
\end{equation}
This count includes all Freiman $2$-isomorphisms from $A$ into $G$ up to translation. In particular, when $A\subseteq G$, the map $v\mapsto v-o$ induces a homomorphism from $U_{2,o}(A)$ to $G$.

\subsection{A projection inequality from difference constraints}\label{subsec:projection_ineq}
We bound the Freiman dimension using differences represented by a selected set of ordered pairs. If $u-v=u'-v'$, then every real-valued Freiman $2$-homomorphism $f$ satisfies $f(u)-f(v)=f(u')-f(v')$. We use orthogonal projection to express this constraint geometrically as an equality between projected incidence vectors. The key estimate is that each represented difference contributes at most $2$ to their total squared norm.

Equip $\R[A]$ with the inner product for which the vectors $e_v$ ($v\in A$) form an orthonormal basis. Identifying real functions on $A$ with vectors in $\R[A]$, we see that the space $W$ of Freiman $2$-homomorphisms into $\R$ is the orthogonal complement of $\operatorname{span}_{\R}\Lambda_2(A)$. Consequently,
\begin{equation*}
\dim W=|A|-\rank\Lambda_2(A)=d_F(A)+1.
\end{equation*}
Let $\one=\sum_{v\in A}e_v$ and let $P$ be the orthogonal projection onto $W_0=W\cap\one^\perp$. Since $W$ contains the constant functions, it follows that
\begin{equation}\label{eq:trace-of-projection}
P\one=0,\qquad \tr P=\dim W_0=d_F(A).
\end{equation}

Choose a set $E$ of ordered pairs of distinct elements of $A$, and put
\[
\cD_E:=\{u-v:(u,v)\in E\},
\qquad
M:=|\cD_E|,
\qquad
E_x:=\{(u,v)\in E:u-v=x\}.
\]
Each ordered pair in $E$ contributes one edge to an undirected multigraph on $A$. Thus, if both $(u,v)$ and $(v,u)$ belong to $E$, the edge $\{u,v\}$ has multiplicity two.

We use the following notation for any multiset $F$ of ordered pairs of distinct vertices of $A$. For $v\in A$ and $U\subseteq A$, let
\[
\deg_F(v,U)
:=
|\{(v,u)\in F:u\in U\}|
+
|\{(u,v)\in F:u\in U\}|,
\qquad
\deg_F(v):=\deg_F(v,A),
\]
where all counts include multiplicities. For disjoint $U,V\subseteq A$, write
\[
e_F(U,V)
:=
|F\cap(U\times V)|+|F\cap(V\times U)|,
\qquad
e_F(U):=|F\cap(U\times U)|.
\]
In particular, we have
\[
e_F(U,V)=\sum_{u\in U}\deg_F(u,V),
\qquad
\sum_{u\in U}\deg_F(u)
=
2e_F(U)+e_F(U,A\setminus U).
\]
The same conventions apply when the vertex set is denoted by $\cC$ or by another letter. Moreover, the \emph{Laplacian} of the multigraph defined by $E$ is
\[
\cL_E
:=
\sum_{(u,v)\in E}(e_u-e_v)(e_u-e_v)\trans,
\]
which satisfies $f\trans\cL_Ef=\sum_{(u,v)\in E}(f(u)-f(v))^2$ and, in particular,
\begin{equation}\label{eq:cut-laplacian}
	\one_U\trans\cL_E\one_U
	=
	e_E(U,A\setminus U)
	\qquad(U\subseteq A).
\end{equation}
Since each vertex occurs at most once in each position in $E_x$, we have $\deg_{E_x}(v)\le2$.

\begin{lemma}\label{lem:projection}
For every $A$ and $E$ as above,
\begin{equation*}
\tr(P\cL_E)=\sum_{(u,v)\in E}\norm{P(e_u-e_v)}_2^2\le 2M.
\end{equation*}
\begin{proof}
	For every vector $z$, we have $\tr(Pzz\trans)=z\trans Pz=\|Pz\|_2^2$, which proves the identity. Fix $x\in\cD_E$ and put $m_x=|E_x|$. Since the vectors $e_u-e_v$, where $(u,v)\in E_x$, are identical modulo $\Lambda_2(A)$, we see that their projections onto $W_0$ coincide. Denote that projection by $p_x$, and put $s_x:=\sum_{(u,v)\in E_x}(e_u-e_v)$. Then
	\[
	\sum_{(u,v)\in E_x}\|P(e_u-e_v)\|_2^2
	=
	m_x\|p_x\|_2^2
	=
	\frac{\|Ps_x\|_2^2}{m_x}
	\le\frac{\|s_x\|_2^2}{m_x}.
	\]
	Each coordinate of $s_x$ belongs to $\{-1,0,1\}$, since a vertex occurs at most once in each position among the pairs in $E_x$. There are at most $2m_x$ nonzero coordinates, and hence $\|s_x\|_2^2\le2m_x$. Thus each $x\in\cD_E$ contributes at most $2$. Summing over $x$ proves the inequality.
\end{proof}
\end{lemma}

\begin{theorem}\label{thm:dimension}
For any nonempty finite subset $A$ of an abelian group,
\begin{equation}\label{eq:dimension}
d_F(A)\leq\frac{|A-A|-1}{|A|}.
\end{equation}
\begin{proof}
	Let $E$ be the set of all ordered pairs of distinct elements of $A$, and let $k=|A|$. Then $M=|A-A|-1$ and $\cL_E=2(kI-\one\one\trans)$. By~\eqref{eq:trace-of-projection}, we find that
	\begin{equation*}
		\tr(P\cL_E)=2\tr\left(P(kI-\one\one\trans)\right)=2k\tr P=2kd_F(A).
	\end{equation*}
	Applying Lemma~\ref{lem:projection} then gives $kd_F(A)\le|A-A|-1$, which completes the proof.
\end{proof}
\end{theorem}

For comparison, suppose that $A$ lies in a torsion-free abelian group, and put $k=|A|$ and $d=d_F(A)$. Then $A$ admits a Freiman $2$-isomorphic model in $\Z^d$ of full affine dimension. Applying the classical dimension estimates to this model gives
\begin{equation}\label{eq:classicaldimension}
	\min\{|A+A|,|A-A|\}
	\ge (d+1)k-\binom{d+1}{2};
\end{equation}
see~\cite[Theorem~5.17, Proposition~5.41 and Corollary~5.42]{tv}. For difference sets, Theorem~\ref{thm:dimension} gives $|A-A|\ge dk+1$. The two bounds are complementary, in the sense that \eqref{eq:classicaldimension} gives a stronger lower bound when $k>\binom{d+1}{2}+1$, whereas ours is stronger when $k<\binom{d+1}{2}+1$. In particular, our estimate avoids the quadratic loss in $d$ and is sharp when $d=k-1$.

For fixed $d\ge2$ and $k$ sufficiently large in terms of $d$, stronger difference-set estimates are known in the torsion-free setting. Following work of Mudgal~\cite{mudgal2021difference,mudgal2022difference}, Conlon and Lim~\cite[Theorem~1.2]{conlonlim2025difference} proved the sharp bound
\[
|A-A|\ge
\left(2d-2+\frac{1}{d-1}\right)k-(2d^2-4d+3).
\]
Nevertheless, Theorem~\ref{thm:dimension} imposes no restriction on the ambient abelian group or on the relative sizes of $d$ and $k$. Moreover, the projection inequality in Lemma~\ref{lem:projection} allows us to replace the full difference set by differences represented by selected pairs, as we shall see in Lemmas~\ref{lem:nearcomplete} and~\ref{lem:dense}.

\begin{example}
	If all nonzero ordered differences of $A$ are distinct, then $\Lambda_2(A)=0$ and both sides of~\eqref{eq:dimension} equal $k-1$, where $k=|A|$. The standard basis of $\F_3^k$ gives such an example for every $k$. At the opposite extreme, a finite subgroup has $d_F(A)=0$ and $\Tor U_2(A)\cong A$.
\end{example}

\subsection{Freiman-dimension bounds under degree conditions}
We use Lemma~\ref{lem:projection} under two degree assumptions. For a nearly complete graph, a Laplacian lower bound gives the dimension estimate with the leading constant needed for the sharp independence bound. Under a general minimum-degree condition, a Frobenius-norm estimate gives a dimension bound sufficient for the discrepancy argument.

\begin{lemma}\label{lem:nearcomplete}
	Suppose that \(E\) consists of both orientations of the edges of a simple graph \(J\) on \(A\), where \(|A|\le k\), and suppose that \(J\) has minimum degree at least \((1-\delta)k\), with \(0<\delta<1/2\). Then
	\[
	d_F(A)\le \frac{M}{(1-2\delta)k}.
	\]
	\begin{proof}
		Let \(L_J\) and \(L_{\overline J}\) denote the Laplacians of \(J\) and its complement on the vertex set \(A\), respectively. Since \(J\) is simple and has minimum degree at least \((1-\delta)k\), every vertex has complement degree at most $|A|-1-(1-\delta)k$. Notice that the Laplacian of a graph of maximum degree \(\Delta\) has operator norm at most \(2\Delta\). To see this, for every \(f\in\mathbb R[A]\) we deduce
		\[
		\sum_{\{u,v\}\in E(J)}(f(u)-f(v))^2
		\le
		2\sum_{\{u,v\}\in E(J)}\bigl(f(u)^2+f(v)^2\bigr)
		\le 2\Delta\|f\|_2^2.
		\]
		Consequently, we find that $L_{\overline J}\preceq2\bigl(|A|-1-(1-\delta)k\bigr)I$, where $X\succeq Y$ means that $X-Y$ is positive semidefinite.
		
		On the subspace \(\one^\perp\), the Laplacian of the complete graph on \(A\) acts as \(|A|I\). Since $L_J+L_{\overline J}=|A|I-\one\one^{\mathsf T}$, it follows that $L_J=|A|I-L_{\overline J}\succeq\bigl(|A|-2(|A|-1-(1-\delta)k)\bigr)I=(2+2(1-\delta)k-|A|)I$ on $\one^\perp$. Since \(|A|\le k\), the coefficient on the right-side is at least $(1-2\delta)k$, which means
		\begin{equation}\label{eq:positivesemidefinite}
			L_J\succeq (1-2\delta)kI
			\qquad\text{on }\one^\perp.
		\end{equation}
		Observe that $\mathcal L_E=2L_J$. Let \(f_1,\dots,f_{d_F(A)}\) be an orthonormal basis of \(W_0=W\cap\one^\perp\). Since \(W_0\subseteq\one^\perp\), applying \eqref{eq:positivesemidefinite} gives
		\[
		\langle f_i,\mathcal L_E f_i\rangle
		=2\langle f_i,L_Jf_i\rangle
		\ge 2(1-2\delta)k
		\]
		for every \(i\). Summing over that basis and using \(\operatorname{tr}(P\mathcal L_E)=\sum_i\langle f_i,\mathcal L_Ef_i\rangle\), we obtain
		\[
		2(1-2\delta)k\,d_F(A)
		\le \operatorname{tr}(P\mathcal L_E)\le 2M,
		\]
		where the last inequality follows from Lemma~\ref{lem:projection}. This gives the result.
	\end{proof}
\end{lemma}

\begin{lemma}\label{lem:dense}
	If \(|A|\le 2k\) and the minimum multigraph degree of \(E\) is at least \(ak\), where \(a>0\), then
	\[
	d_F(A)+1\le C_a\left(1+\frac{M}{k}\right)
	\]
	for some constant $C_a>0$.
	\begin{proof}
		Write $\mathcal L_E=D_E-B_E$, where \(D_E\) is the diagonal degree matrix and \(B_E\) is the adjacency matrix of the multigraph \(E\), where entries are counted with multiplicity.
		
		On the one hand, since every vertex has degree at least \(ak\), we have $D_E\succeq akI$. Recall that \(P\) is the orthogonal projection onto \(W_0=W\cap\one^\perp\), and that $\operatorname{rank}(P)=\operatorname{tr}(P)=d_F(A)$. Therefore
		\begin{equation}\label{eq:diagprojtrace}
			\operatorname{tr}(PD_E)
			\ge ak\,\operatorname{tr}(P)
			=ak\,d_F(A).
		\end{equation}
		On the other hand, since every entry of \(B_E\) has absolute value at most \(2\) and has at most \(|A|^2\le 4k^2\) entries, its Frobenius norm satisfies $\|B_E\|_{\mathrm F}\le 2|A|\le 4k$. By Cauchy--Schwarz inequality for the Frobenius inner product, it follows that
		\[
		\bigl|\operatorname{tr}(PB_E)\bigr|
		\le \|P\|_{\mathrm F}\|B_E\|_{\mathrm F}=\sqrt{\tr P^2}\|B_E\|_{\mathrm F}\le 4k\sqrt{d_F(A)}.
		\]
		Combining this with \eqref{eq:diagprojtrace} then yields
		\[
		\operatorname{tr}(P\mathcal L_E)
		=
		\operatorname{tr}(PD_E)-\operatorname{tr}(PB_E)
		\ge ak\,d_F(A)-4k\sqrt{d_F(A)}\ge \frac12ak\,d_F(A)-\frac{8k}{a}.
		\]
		Hence, by Lemma~\ref{lem:projection}, we obtain that
		\[
		d_F(A)
		\le \frac{4M}{ak}+\frac{16}{a^2}\le \left(\frac4a+\frac{16}{a^2}+1\right)\left(1+\frac{M}{k}\right).
		\]
		Taking $C_a=1+4/a+16/a^2$ proves the result.
	\end{proof}
\end{lemma}

\section{Bounding torsion subgroup by sampling differences}\label{sec:torsion}
We now bound the order of the torsion subgroup of $U_2(A)$. In~\eqref{eq:homcount}, this order is raised to the power $r$, so an exponential bound in $k$ would be too costly when few distinct differences occur. We obtain a sharper bound by sampling difference classes and using approximate character values on those classes to count the characters of the torsion subgroup.

Throughout this section and Section~\ref{sec:hosts}, let $A$ be a nonempty finite subset of an abelian group, and let $E$ be a set of ordered pairs of distinct elements of $A$. We assume that
\begin{equation}\label{eq:dense-pair-hypotheses}
	k\ge2,\qquad |A|\le2k,\qquad
	\min_{v\in A}\deg_E(v)\ge ak,
	\qquad 0<a\le1,
\end{equation}
and write
\[
M:=|\cD_E|,
\qquad
D:=1+\frac{M}{k}.
\]
Our goal is to prove $\log|\Tor U_2(A)|\le C_aDL_k$.

\subsection{Spectral sampling of differences}
Our goal is to keep only a small number of differences while retaining enough information about the Laplacian of the full multigraph. To do this, we sample a subset \(I\subseteq\cD_E\) by including each difference independently with probability \(q\), and retain every edge in \(E_x\) whenever \(x\in I\). Thus the resulting multigraph has Laplacian $\cL_I:=\sum_{x\in I}\cL_x$, where \(\cL_x\) is the Laplacian contributed by the edges in $E_x$. The expected sampled Laplacian is therefore
\[
\E\cL_I=q\cL_E.
\]
We will show that some choice of \(I\) is small while making \(\cL_I\) close to \(q\cL_E\) in operator norm. Each vertex of the sampled multigraph has degree at most two among the pairs in \(E_x\), since it can occur at most once in each position. In the full multigraph, each vertex has degree at most \(2(|A|-1)\le4k\). The Laplacian bound $2\Delta I$ for a graph of maximum degree \(\Delta\) therefore gives
\[
0\preceq\cL_x\preceq4I,
\qquad
0\preceq\cL_E=\sum_{x\in\cD_E}\cL_x\preceq8kI.
\]

The following consequence of~\cite[Theorem~1.4]{tropp} will be used.
\begin{lemma}[Matrix Bernstein inequality]\label{lem:bernstein}
	Let \(Y_1,\ldots,Y_m\) be independent, mean-zero, self-adjoint \(b\times b\) real random matrices. Suppose that \(\norm{Y_i}\le R\) almost surely for every \(i\), and that $\norm{\sum_{i=1}^m \E Y_i^2}\le \sigma^2$. Then, for every \(u>0\),
	\begin{equation*}
		\Prob\left(\left\|\sum_{i=1}^mY_i\right\|\ge u\right)
		\le
		2b\exp\left(-\frac{u^2}{2(\sigma^2+Ru/3)}\right).
	\end{equation*}
	Here \(\norm{\cdot}\) denotes the operator norm. Taking $b=1$ gives the scalar Bernstein inequality.
	\begin{proof}
		Apply~\cite[Theorem~1.4]{tropp} to both $\{Y_i\}$ and $\{-Y_i\}$, with the same bounds $R$ and $\sigma^2$. Writing $S=\sum_iY_i$, by the self-adjointness of $S$ we have
		\[
		\|S\|=\max\{\lambda_{\max}(S),\lambda_{\max}(-S)\},
		\]
		where $\lambda_{\max}$ represents the largest eigenvalue of a real matrix. A union bound then gives the required bound.
	\end{proof}
\end{lemma}

\begin{lemma}[Spectral sampling]\label{lem:spectral}
	For each \(0<\gamma<1\), there exists a constant \(c_\gamma\ge1\) such that, with $q=\min\{1,c_\gamma L_k/k\}$, there is a set \(I\subseteq\cD_E\) satisfying
	\begin{equation}\label{eq:samplelap}
		|I|\le4qM\le4c_\gamma DL_k
		\qquad\text{and}\qquad
		\left\|\sum_{x\in I}\cL_x-q\cL_E\right\|\le\gamma qk.
	\end{equation}
	Writing $E_I:=\bigcup_{x\in I}E_x$, we also have
	\begin{equation}\label{eq:degree_in_multigraph}
		\bigl|\deg_{E_I}(v)-q\deg_E(v)\bigr|
		\le\gamma qk
		\qquad(v\in A).
	\end{equation}
	In particular,
	\[
	(a-\gamma)qk
	\le\deg_{E_I}(v)
	\le(4+\gamma)qk
	\le5qk.
	\]
	\begin{proof}
		If \(q=1\), then taking \(I=\cD_E\) would suffice. Now suppose \(q<1\), and include each \(x\in\cD_E\) independently with probability \(q\). Let \(\xi_x\) be the indicator of \(x\) being included, and set
		\[
		Y_x=(\xi_x-q)\cL_x.
		\]
		We see that these matrices are independent, mean-zero, and self-adjoint. Since \(0\preceq\cL_x\preceq4I\), we have \(\norm{Y_x}\le4\). Also, \(\cL_x^2\preceq4\cL_x\) yields
		\[
		\left\|\sum_{x\in\cD_E}\E Y_x^2\right\|
		=
		\left\|q(1-q)\sum_{x\in\cD_E}\cL_x^2\right\|
		\le 4q\|\cL_E\|
		\le32qk.
		\]
		Apply Lemma~\ref{lem:bernstein} with \(b=|A|\le2k\), \(R=4\), and \(u=\gamma qk\). Then for an absolute constant \(c>0\), the operator-norm bound in~\eqref{eq:samplelap} fails with probability at most $4k\exp(-c\gamma^2qk)$. Because \(qk=c_\gamma L_k\), this probability is at most \(1/4\) when \(c_\gamma\) is sufficiently large. Moreover, since \(\E|I|=qM\), applying Markov's inequality yields $\Prob(|I|>4qM)\le1/4$. Thus there is a choice of \(I\) for which both bounds in~\eqref{eq:samplelap} hold. Finally, since the diagonal entries of $\cL_I-q\cL_E$ are $\deg_{E_I}(v)-q\deg_E(v)$, we conclude that their absolute values are bounded by the operator norm, which proves~\eqref{eq:degree_in_multigraph}.
	\end{proof}
\end{lemma}

\subsection{Counting characters of the torsion subgroup}
A finite abelian group has as many characters as its elements. We therefore bound the torsion order by counting characters. The argument has two stages. First, a spectral sample partitions chosen character extensions into classes of small Euclidean diameter. Within each class, a second sample distinguishes at least half of the extensions by means of pointwise comparison.

Our main result of this section is the following. Recall that we have assumed $k\ge2$, $|A|\le2k$, and the multigraph defined by $E$ has minimum degree at least $ak$, where $0<a\le1$.
\begin{theorem}\label{thm:torsion}
	Under the standing hypotheses on \(A\) and \(E\),
	\begin{equation}\label{eq:torsion}
		\log|\Tor U_2(A)|\le C_aDL_k.
	\end{equation}
	Consequently, if \(k=|A|\ge2\), then
	\begin{equation*}
		|\Tor U_2(A)|\le (2k)^{C|A-A|/k}
	\end{equation*}
	for an absolute constant \(C\).
\end{theorem}
We first say a few words about this theorem. In fact, the torsion subgroup of $U_2(A)$ has a natural description through the Freiman relation lattice $\Lambda_2(A)$. By the definition \(U_2(A)=\Z[A]/\Lambda_2(A)\), the torsion classes are precisely those represented by integer vectors in the rational span of \(\Lambda_2(A)\). In other words, we have
\[
|\Tor U_2(A)|
=
\bigl[\Z[A]\cap\operatorname{span}_{\mathbb Q}\Lambda_2(A):
\Lambda_2(A)\bigr].
\]
Put \(h=\rank\Lambda_2(A)=|A|-1-d_F(A)\). Using Smith normal form, we see that this index is the greatest common divisor of the \(h\times h\) minors of the matrix whose rows are the Freiman \(2\)-relation vectors. Consequently, applying Schinzel's determinant inequality~\cite{schinzel1978inequality} one obtains
\begin{equation}\label{eq:determinant_torsion}
	|\Tor U_2(A)|\le 2^{|A|-1-d_F(A)}.
\end{equation}
For more details of this bound, we refer to~\cite[\S20.4]{grynkiewicz2013structural}. For Theorem~\ref{thm:torsion}, we give a bound that also takes into account the number \(M=|\cD_E|\) of differences represented by a set \(E\) of ordered pairs of distinct elements in $A$. If \(|A|\le 2k\) and the multigraph defined by \(E\) has minimum degree at least \(ak\), then we show that
\begin{equation*}
	\log|\Tor U_2(A)|\le C_a(1+M/k)L_k.
\end{equation*}
For fixed \(a>0\) and \(M=O(k)\), this bounds \(|\Tor U_2(A)|\) by a polynomial in \(k\), whereas the upper bound in~\eqref{eq:determinant_torsion} can be exponential in \(k\). This matters in~\eqref{eq:homcount}, where the torsion order is raised to the power \(r\); in that regime, Theorem~\ref{thm:torsion} bounds the logarithm of the torsion factor by \(O(rL_k)\), whereas~\eqref{eq:determinant_torsion} yields $O(rk)$.

We now turn to the proof of Theorem~\ref{thm:torsion}. Let $T=\Tor U_2(A)$ and $\T=\{z\in\C:|z|=1\}$. For each character $\psi\in\widehat T$, choose an extension $\chi_\psi:U_2(A)\to\T$, which exists since $T$ is a direct summand of $U_2(A)$. Represent $\chi_\psi$ by the vector
\[
z^{(\psi)}
:=\bigl(\chi_\psi(\bar e_v)\bigr)_{v\in A}
\in\T^A,
\]
and put
\[
\cX:=\{z^{(\psi)}:\psi\in\widehat T\}.
\]
Since the elements $\bar e_v$ generate $U_2(A)$, distinct characters of $T$ give distinct vectors. Consequently,
\[
|\cX|=|\widehat T|=|T|.
\]
For $z=z^{(\psi)}\in\cX$, it follows from \eqref{eq:universal-difference} that
\[
z[x]:=\chi_\psi(g_x)
=z_u\overline{z_v}
\qquad (u-v=x)
\]
depends only on $x$. We call $z[x]$ the \emph{phase} of $x$.
\begin{lemma}\label{lem:character_separation}
	We have $\max_{v\in A}|z_v-z'_v|\geq 1$ whenever $z\neq z'$.
	\begin{proof}
		Suppose $z,z'\in\cX$ and $\max_v|z_v-z'_v|<1$. Write $z_v\overline{z'_v}=\mathrm{e}^{i\theta_v}$ with $|\theta_v|<\pi/3$. For every relation $u-v=u'-v'$ in $A$, applying $z_u\overline{z_v}=z_{u'}\overline{z_{v'}}$ gives
		\[
		\theta_u-\theta_v-\theta_{u'}+\theta_{v'}\in2\pi\Z.
		\]
		The absolute value of this expression is less than $4\pi/3$, so it vanishes. Thus $v\mapsto\theta_v$ induces a homomorphism from $U_2(A)$ to $\R$, which therefore vanishes on $T$. Exponentiating shows that the original characters represented by $z$ and $z'$ agree on $T$, and hence $z=z'$.
	\end{proof}
\end{lemma}

In the following two lemmas, we bound $|T|=|\cX|$ through constructing a tessellation of $\cX$.
\begin{lemma}\label{lem:character_partition_with_euclidean_diam}
	For every \(0<\rho<1\), there is a partition \(\mathcal P\) of \(\cX\) into at most $\exp(C_{a,\rho}DL_k)$ classes, each of \(\ell^2\)-diameter at most \(\rho\sqrt{k}\). More precisely, for every class \(\mathcal B\in\mathcal P\) we have
	\[
	\max_{z,z'\in\mathcal B}
	\left(\sum_{v\in A}|z_v-z'_v|^2\right)^{1/2}
	\le \rho\sqrt{k}.
	\]
	\begin{figure}[htbp]
		\centering
		\begin{tikzpicture}[
			font=\small,
			>=Stealth,
			point/.style={
				circle,
				fill=black,
				inner sep=0pt,
				minimum size=4.5pt
			},
			openpoint/.style={
				circle,
				draw=black,
				fill=white,
				line width=0.8pt,
				inner sep=0pt,
				minimum size=5pt
			},
			projection/.style={
				phaseblue,
				densely dashed,
				line width=1pt
			},
			rounding/.style={
				phaseorange,
				line width=1.2pt
			}
			]
			
			\begin{scope}
				
				\node at (0,2.95)
				{\textbf{(a)} Partition by sampled phases};
				
				\fill[black!2] (0,0) circle (2);
				\draw[black!65, line width=0.65pt]
				(0,0) circle (2);
				
				\foreach \ang in {22.5,67.5,...,337.5}{
					\draw[black!60, line width=0.6pt]
					(\ang:1.93) -- (\ang:2.07);
				}
				
				\draw[phaseblue!35, line width=4pt]
				(67.5:2) arc (67.5:112.5:2);
				
				\draw[phaseblue, line width=1pt]
				(67.5:2) arc (67.5:112.5:2);
				
				\node[phaseblue] at (90:2.38)
				{$J_{j_x}$};
				
				\coordinate (Z)  at (108:2);
				\coordinate (Zp) at (72:2);
				
				\draw[phaseblue, line width=1.2pt]
				(Z) -- (Zp)
				node[midway,below=3pt] {$\le\tau$};
				
				\node[point] at (Z) {};
				\node[openpoint] at (Zp) {};
				
				\node[above left=2pt] at (Z) {$z[x]$};
				\node[above right=2pt] at (Zp) {$z'[x]$};
				
				\coordinate (Hu) at (228:2);
				\coordinate (Hv) at (192:2);
				
				\draw[phaseorange, line width=1.2pt]
				(Hu) -- (Hv);
				
				\node[point] at (Hu) {};
				\node[openpoint] at (Hv) {};
				
				\node[below left=2pt] at (Hu) {$h_u$};
				\node[left=3pt] at (Hv) {$h_v$};
				
				\draw[->,black!65, line width=0.8pt]
				(90:1.05) arc (90:210:1.05);
				
				\node at (150:0.55) {$\times\xi$};
				
				\fill (0,0) circle (1.1pt);
				\node[below right] at (0,0) {$0$};
				\node at (325:2.25) {$\T$};
				
				\node at (0,-2.65)
				{$|h_u-h_v|=|z[x]-z'[x]|\le\tau$};
				
			\end{scope}
			
			
			\draw[->,black!75, line width=0.9pt]
			(2.25,0) --
			node[midway,above=4pt,font=\scriptsize]
			{Spectral estimate}
			node[midway,below=4pt,font=\scriptsize]
			{$\|h-P_Uh\|_2\le\delta$}
			(4.95,0);
			
			\begin{scope}[xshift=7.2cm]
				
				\node at (0,2.95)
				{\textbf{(b)} Refinement by a $\delta$-net};
				
				\fill[phaseblue!5] (0,0) circle (2);
				\draw[black!60, line width=0.65pt]
				(0,0) circle (2);
				
				\draw[black!65, line width=0.65pt]
				(-2.12,0) -- (2.12,0)
				node[right] {$U$};
				
				\coordinate (P) at (0,0);
				
				\coordinate (Hone) at (-0.88,0.92);
				\coordinate (Htwo) at (0.88,-0.92);
				
				\coordinate (Qone) at (-0.88,0);
				\coordinate (Qtwo) at (0.88,0);
				
				\draw[->,black!55, line width=0.6pt]
				(P) -- (0,2)
				node[pos=0.75,right] {$2\delta$};
				
				\draw[projection]
				(Hone) -- (Qone)
				node[midway,left=2pt,font=\scriptsize]
				{$\le\delta$};
				
				\draw[projection]
				(Htwo) -- (Qtwo)
				node[midway,right=2pt,font=\scriptsize]
				{$\le\delta$};
				
				\draw[rounding]
				(Qone) -- (P)
				node[midway,above=2pt,font=\scriptsize]
				{$\le\delta$};
				
				\draw[rounding]
				(P) -- (Qtwo)
				node[midway,below=3pt,font=\scriptsize]
				{$\le\delta$};
				
				\draw[black!60,thin]
				(-0.88,0.13) -- (-0.75,0.13)
				-- (-0.75,0);
				
				\draw[black!60,thin]
				(0.88,-0.13) -- (0.75,-0.13)
				-- (0.75,0);
				
				\node[point] at (Hone) {};
				\node[point] at (Htwo) {};
				
				\node[above=2pt] at (Hone) {$h_1$};
				\node[below=2pt] at (Htwo) {$h_2$};
				
				\node[openpoint] at (Qone) {};
				\node[openpoint] at (Qtwo) {};
				
				\node[below left=2pt] at (Qone) {$P_Uh_1$};
				\node[above right=2pt] at (Qtwo) {$P_Uh_2$};
				
				\fill[phaseorange] (P) circle (2.5pt);
				\node[below left=3pt] at (P) {$p$};
				
				\node at (0,-2.65)
				{$\|h_1-h_2\|_2\le4\delta=\rho\sqrt{k}$};
				
			\end{scope}
			
		\end{tikzpicture}
		
		\caption{The two stages of constructing the partition in Lemma~\ref{lem:character_partition_with_euclidean_diam}.
			(a) For a sampled difference \(x=u-v\), let the phases \(z[x]\) and \(z'[x]\) lie in the same arc. Multiplication by \(\xi=z_v\overline{z'_u}\) rotates them to \(h_u\) and \(h_v\), respectively, preserving their distance.
			(b) The horizontal line represents the low-eigenvalue subspace \(U\). Each relative phase vector \(h_i\) is within distance \(\delta\) of its projection \(P_Uh_i\), and each projection is within distance \(\delta\) of its assigned net point. The two vectors $h_1,h_2$ shown are assigned to the same net point \(p\); hence each \(h_i\) is within \(2\delta\) of \(p\), so \(\|h_1-h_2\|_2\le4\delta=\rho\sqrt{k}\).}
		\label{fig:character-partition}
	\end{figure}
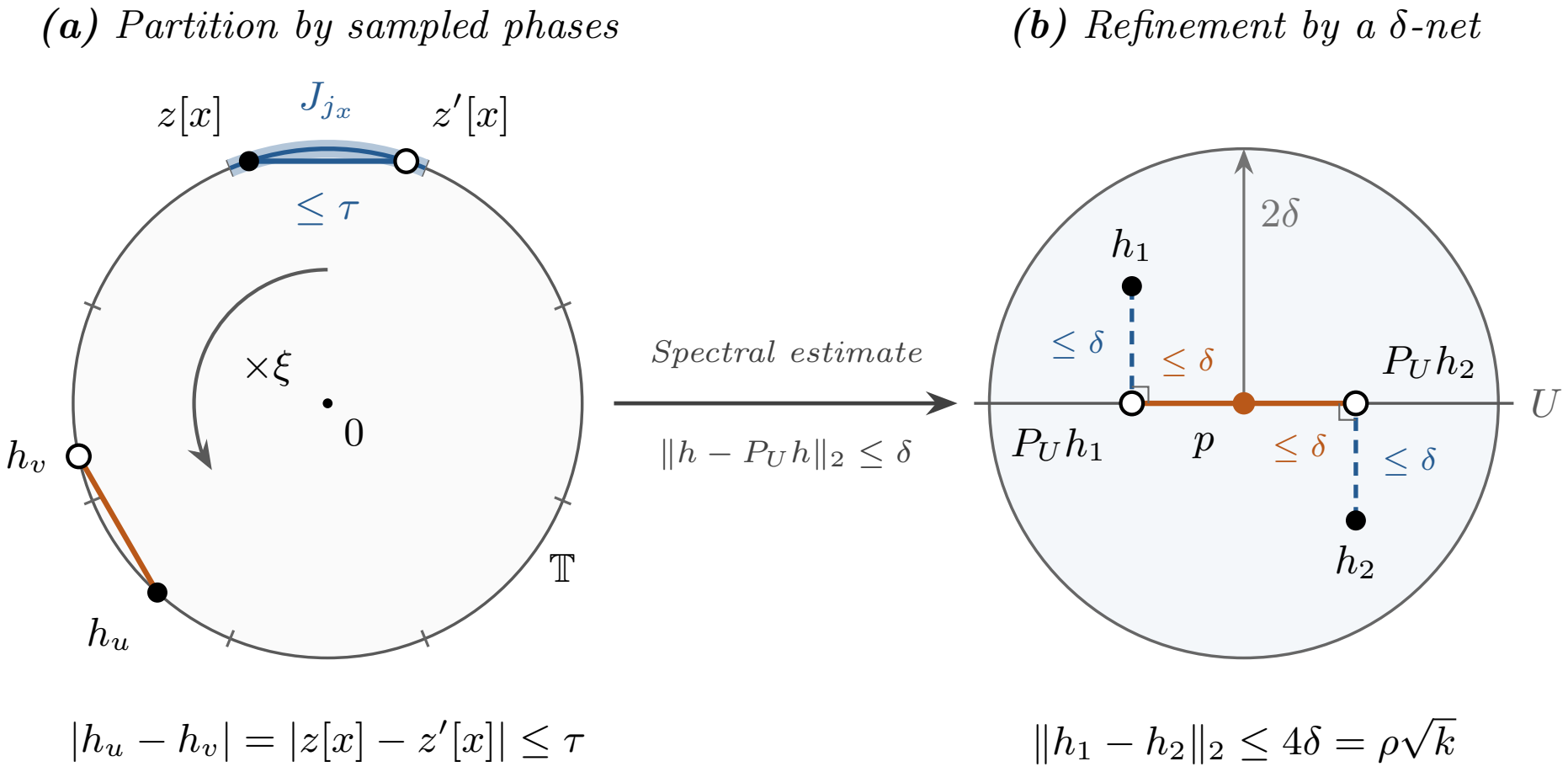
	\begin{proof}
		Roughly speaking, we construct the partition in two stages, as illustrated in Figure~\ref{fig:character-partition}. First, we group the vectors according to the arcs containing their phases on a small set of sampled differences. Lemma~\ref{lem:spectral} then allows us to approximate the resulting relative phase vectors by vectors in a subspace of bounded dimension. Finally, we refine each class by approximating these projections with a Euclidean net.
		
		Choose \(0<\gamma,\tau<1\), depending only on \(a\) and \(\rho\), sufficiently small so that $2(5\tau^2+2\gamma)/a\le\rho^2/16$. Choose the set \(I\subseteq\cD_E\) supplied by Lemma~\ref{lem:spectral} for
		this value of \(\gamma\), and write $\cL_I=\sum_{x\in I}\cL_x$. Partition \(\T\) into disjoint arcs \(J_1,\ldots,J_s\), each of diameter at most \(\tau\). For each \(z\in\cX\), define its record
		\[
		\mathbf j(z)=\bigl(j_x(z)\bigr)_{x\in I},
		\qquad
		\text{where }j_x(z)\text{ is the unique index such that }z[x]\in J_{j_x(z)}.
		\]
		Let \(\mathcal J=\{\mathbf j(z):z\in\cX\}\) be the set of all these records. For each record \(\mathbf j\in\mathcal J\), let $\mathcal B_{\mathbf j}=\{z\in\cX:\mathbf j(z)=\mathbf j\}$. Then the nonempty sets \(\mathcal B_{\mathbf j}\) form a partition of \(\cX\) into classes. In particular, if \(z,z'\in\mathcal B_{\mathbf j}\), then for every
		\(x\in I\), both \(z[x]\) and \(z'[x]\) lie in the same arc
		\(J_{j_x}\), and hence \(|z[x]-z'[x]|\le\tau\).
		There are at most \(s^{|I|}\) such classes.
		
		Fix a nonempty class $\mathcal B_{\mathbf j}$ above and choose a representative \(z'\) from it. For each \(z\in\mathcal B_{\mathbf j}\), we define its \emph{relative phase} \(h\in\C^A\) by
		\begin{equation*}
			h_v=z_v\overline{z'_v},\qquad v\in A
		\end{equation*}
		If \(x\in I\) and \((u,v)\in E_x\), put \(\xi:=z_v\overline{z'_u}\in\T\). Then
		\[
		\xi z[x]=h_u,\qquad \xi z'[x]=h_v.
		\]
		Since multiplication by \(\xi\) is a rotation of the unit circle, we obtain
		\[
		|h_u-h_v|=|z[x]-z'[x]|\le\tau,
		\]
		as illustrated in Figure~\ref{fig:character-partition}(a). Let \(E_I=\bigcup_{x\in I}E_x\) and regard \(E_I\) as a multigraph on \(A\). Then its Laplacian is \(\cL_I=\sum_{x\in I}\cL_x\). By~\eqref{eq:degree_in_multigraph}, we have $|E_I|=\sum_{v\in A}\deg_{E_I}(v)/2\le5qk|A|/2\le5qk^2$. It follows that
		\[
		h^*\cL_Ih
		=\sum_{x\in I}\ \sum_{(u,v)\in E_x}|h_u-h_v|^2
		\le 5qk^2\tau^2,
		\]
		where $h^*$ is the conjugate transpose of $h$. The estimate in \eqref{eq:samplelap} also gives $\cL_I\succeq q\cL_E-\gamma qk I$. By \(\|h\|_2^2=|A|\le2k\), this yields
		\begin{equation}\label{eq:partition-phase-energy}
			h^*\cL_Eh
			\le q^{-1}h^*\cL_Ih+\gamma k\|h\|_2^2
			\le (5\tau^2+2\gamma)k^2.
		\end{equation}
		
		We next isolate the low-eigenvalue directions of \(\cL_E\). Let \(U\) be the complex span of its eigenvectors with eigenvalue less than \(ak/2\), and put \(d_U=\dim_{\C}U\). Write \(\cL_E=D_E-B_E\) as in the proof of Lemma~\ref{lem:dense}, where \(D_E\) is the diagonal degree matrix and \(B_E\) is the adjacency matrix of the multigraph \(E\). For every unit eigenvector \(u\in U\) with eigenvalue \(\mu<ak/2\), the minimum-degree assumption $D_E\succeq akI$ then gives
		\[
		\|B_Eu\|_2\ge |u^*B_Eu|=u^*D_Eu-\mu\ge ak-\mu>ak/2.
		\]
		Every entry of \(B_E\) has absolute value at most \(2\), and \(|A|\le2k\), so \(\|B_E\|_{\mathrm F}\le2|A|\le4k\). Summing the preceding inequality over an orthonormal eigenbasis of \(U\) yields
		\[
		d_U(ak/2)^2\le\|B_E\|_{\mathrm F}^2\le16k^2,
		\]
		which is \(d_U\le64/a^2\). Write \(h=P_Uh+(I-P_U)h\). Since \(U\) and \(U^\perp\) are invariant under \(\cL_E\), the spectral theorem gives
		\[
		h^*\cL_Eh
		\ge ((I-P_U)h)^*\cL_E((I-P_U)h)
		\ge \frac{ak}{2}\|(I-P_U)h\|_2^2.
		\]
		Indeed, all eigenvalues of \(\cL_E\) on \(U^\perp\) are at least \(ak/2\). Therefore, combining this with \eqref{eq:partition-phase-energy} gives
		\begin{equation}\label{eq:approx_projection}
			\|h-P_Uh\|_2^2\le \frac{2}{ak}h^*\cL_Eh\le \frac{2(5\tau^2+2\gamma)}{a}\,k\le \frac{\rho^2k}{16},
		\end{equation}
		where the last inequality follows from our choice of \(\tau\) and \(\gamma\).
		
		Set
		\[
		\delta=\frac{\rho\sqrt{k}}4
		\qquad\text{and}\qquad
		\mathcal Q=\{u\in U:\|u\|_2\le\sqrt{2k}\}.
		\]
		For every \(z\in\mathcal B_{\mathbf j}\), we have $\|P_Uh\|_2\le\|h\|_2=\sqrt{|A|}\le\sqrt{2k}$, so \(P_Uh\in\mathcal Q\), and the preceding estimate \eqref{eq:approx_projection} gives $\|h-P_Uh\|_2\le\delta$. Choose a maximal \(\delta\)-separated subset \(\mathcal N\subseteq\mathcal Q\). By maximality, \(\mathcal N\) is a \(\delta\)-net for \(\mathcal Q\). Moreover, the open balls of radius \(\delta/2\) centered at its points are pairwise disjoint and are contained in the ball of radius \(\sqrt{2k}+\delta/2\) centered at the origin. Since \(U\) has real dimension \(2d_U\), a sphere-packing bound yields
		\[
		|\mathcal N|
		\le
		\left(\frac{2\sqrt{2k}}{\delta}+1\right)^{2d_U}
		=
		\left(\frac{8\sqrt2}{\rho}+1\right)^{2d_U}.
		\]
		
		For every record \(\mathbf j\in\mathcal J\), choose a representative \(z^{(\mathbf j)}\in\mathcal B_{\mathbf j}\), and define
		\[
		h_{\mathbf j}(z)_v
		=z_v\overline{z^{(\mathbf j)}_v}
		\qquad (z\in\mathcal B_{\mathbf j},\ v\in A).
		\]
		Fix an ordering of the net \(\mathcal N\). For a fixed \(z\in\mathcal B_{\mathbf j}\), let \(\nu_{\mathbf j}(z)\) be the first point \(p\in\mathcal N\) minimizing $\|P_Uh_{\mathbf j}(z)-p\|_2$. Then the nonempty sets
		\[
		\mathcal B_{\mathbf j,p}
		=
		\{z\in\mathcal B_{\mathbf j}:
		\nu_{\mathbf j}(z)=p\},
		\]
		which can be interpreted as the \emph{Voronoi cell} of $p$, form a partition $\mathcal P$ of \(\cX\). Now we verify the required properties of $\mathcal P$. If \(z\in\mathcal B_{\mathbf j,p}\), then
		\[
		\|h_{\mathbf j}(z)-p\|_2
		\le
		\|h_{\mathbf j}(z)-P_Uh_{\mathbf j}(z)\|_2
		+
		\|P_Uh_{\mathbf j}(z)-p\|_2
		\le 2\delta.
		\]
		Consequently, if \(z_1,z_2\in\mathcal B_{\mathbf j,p}\), then $\|h_{\mathbf j}(z_1)-h_{\mathbf j}(z_2)\|_2\le\|h_{\mathbf j}(z_1)-p\|_2+\|h_{\mathbf j}(z_2)-p\|_2\le4\delta=\rho\sqrt{k}$. Since \(|z^{(\mathbf j)}_v|=1\) for every \(v\in A\), coordinatewise multiplication by \(\overline{z^{(\mathbf j)}}\) preserves the \(\ell^2\)-norm. Therefore
		\[
		\|z_1-z_2\|_2
		=
		\|h_{\mathbf j}(z_1)-h_{\mathbf j}(z_2)\|_2
		\le\rho\sqrt{k},
		\]
		which means every class \(\mathcal B_{\mathbf j,p}\) has \(\ell^2\)-diameter at most \(\rho\sqrt{k}\).
		
		Notice that there are at most \(s^{|I|}\) possible records, and at most \(|\mathcal N|\) choices of \(p\) for each record. Hence
		\begin{equation}\label{eq:partition_size}
			|\mathcal P|
			\le s^{|I|}|\mathcal N|
			\le
			\exp\left(
			|I|\log s
			+
			2d_U\log\left(1+\frac{8\sqrt2}{\rho}\right)
			\right).
		\end{equation}
		By \eqref{eq:samplelap}, we see that $|I|\le4c_\gamma DL_k$, while \(d_U\le64/a^2\). Since \(s\), \(\gamma\), and \(\rho\) depend only on \(a\) and \(\rho\), the right-hand side of \eqref{eq:partition_size} is at most $\exp(C_{a,\rho}DL_k)$. This proves the claim.
	\end{proof}
\end{lemma}

\begin{lemma}\label{lem:pointwise_control}
	Let \(\mathcal B\subseteq\cX\) be nonempty. Suppose there is a vector \(w\in\mathcal B\) such that
	\[
	\|z-w\|_2\le \frac{\sqrt{ak}}{100}
	\qquad\text{for all }z\in\mathcal B.
	\]
	Then \(|\mathcal B|\le \exp(C_aDL_k)\).
	\begin{figure}[htbp]
		\centering
		\begin{tikzpicture}[
			font=\small,
			>=Stealth,
			point/.style={
				circle,
				fill=black,
				inner sep=0pt,
				minimum size=4.5pt
			},
			bound/.style={
				black!65,
				densely dashed,
				line width=0.85pt
			},
			transport/.style={
				->,
				line width=1pt
			}
			]
			
			\begin{scope}
				
				\node at (0,3.05)
				{\textbf{(a)} Two strict majorities at $v$};
				
				\fill[phaseblue,fill opacity=0.09]
				(-1.18,1.25)
				ellipse [x radius=1.72cm,y radius=0.62cm];
				
				\fill[phaseorange,fill opacity=0.09]
				(1.18,1.25)
				ellipse [x radius=1.72cm,y radius=0.62cm];
				
				\draw[phaseblue,line width=0.85pt]
				(-1.18,1.25)
				ellipse [x radius=1.72cm,y radius=0.62cm];
				
				\draw[phaseorange,line width=0.85pt]
				(1.18,1.25)
				ellipse [x radius=1.72cm,y radius=0.62cm];
				
				\node[phaseblue] at (-1.55,2.24)
				{$A\setminus B_{z_1}$};
				
				\node[phaseorange] at (1.55,2.24)
				{$A\setminus B_{z_2}$};
				
				\coordinate (V) at (0,-0.85);
				\coordinate (U) at (0,1.25);
				
				\foreach \xx in {-2.30,-1.12,1.12,2.30}{
					\draw[black!50,line width=0.7pt]
					(V) -- (\xx,1.25);
					\node[point] at (\xx,1.25) {};
				}
				
				\draw[black,line width=1.25pt] (V) -- (U);
				
				\node[point,minimum size=5.5pt] at (V) {};
				\node[point,minimum size=5.5pt] at (U) {};
				
				\node[below=2pt] at (V) {$v$};
				\node[above=1pt] at (U) {$u$};
				
				\node at (0,-1.93)
				{$u\notin B_{z_1}\cup B_{z_2}$};
				
			\end{scope}
			
			
			\draw[black!25,line width=0.5pt]
			(3.5,2.65) -- (3.5,-1.55);
			
			\begin{scope}[
				shift={(7.15,0.55)},
				inner sep=1.5pt
				]
				
				\node at (0,2.50)
				{\textbf{(b)} From $u$ to $v$ by rotations};
				
				\fill[black!2] (0,0) circle (1.85);
				
				\draw[black!55,line width=0.65pt]
				(0,0) circle (1.85);
				
				
				\coordinate (Uone) at (255:1.85);
				\coordinate (Utwo) at (180:1.85);
				\coordinate (W)    at (217.5:1.85);
				
				\coordinate (Xone) at (340:1.85);
				\coordinate (Xtwo) at (305:1.85);
				
				
				\draw[phaseblue!30,line width=4pt]
				(176:1.85) arc (176:259:1.85);
				
				\draw[phaseblue,line width=1pt]
				(176:1.85) arc (176:259:1.85);
				
				\foreach \ang in {176,259}{
					\draw[phaseblue,line width=0.7pt]
					(\ang:1.77) -- (\ang:1.93);
				}
				
				\draw[phaseblue,line width=1.05pt]
				(Uone) -- (Utwo);
				
				\fill[phaseblue] (Uone) circle (2.3pt);
				\fill[phaseblue] (Utwo) circle (2.3pt);
				
				\draw[phaseblue,fill=white,line width=0.9pt]
				(W) circle (2.3pt);
				
				\node[below=3pt] at (Uone) {$z_{1,u}$};
				\node[left=4pt] at (Utwo) {$z_{2,u}$};
				
				\node[phaseblue,below left=2pt] at (W)
				{$w_u$};
				
				\node[phaseblue] at (203:2.38)
				{$I_u$};
				
				
				\draw[phaseorange!35,line width=4pt]
				(302:1.85) arc (302:343:1.85);
				
				\draw[phaseorange,line width=1pt]
				(302:1.85) arc (302:343:1.85);
				
				\foreach \ang in {302,343}{
					\draw[phaseorange,line width=0.7pt]
					(\ang:1.77) -- (\ang:1.93);
				}
				
				\draw[phaseorange,line width=1.05pt]
				(Xone) -- (Xtwo);
				
				\fill[phaseorange] (Xone) circle (2.3pt);
				\fill[phaseorange] (Xtwo) circle (2.3pt);
				
				\node[right=4pt] at (Xone) {$\xi_1$};
				\node[below=3pt] at (Xtwo) {$\xi_2$};
				
				\node[phaseorange] at (322.5:2.35)
				{$J$};
				
				
				\draw[
				->,
				phaseblue,
				line width=0.9pt
				]
				(213:1.30) arc (213:146:1.30);
				
				\node[phaseblue] at (-0.83,0)
				{$\times\xi_1$};
				
				\draw[
				->,
				phaseorange,
				line width=0.9pt
				]
				(322:1.47) arc (322:392:1.47);
				
				\node[phaseorange] at (0.85,0)
				{$\times z_{2,u}$};
				
				\fill (0,0) circle (1.1pt);
				\node[below=2pt,font=\scriptsize] at (0,0)
				{$0$};
				
				
				\coordinate (Vone) at (145:1.85);
				\coordinate (Y)    at (70:1.85);
				\coordinate (Vtwo) at (35:1.85);
				
				\draw[phaseblue,line width=1.25pt]
				(Vone) -- (Y);
				
				\node[phaseblue] at (117:2.14)
				{$\le 2b$};
				
				\draw[phaseorange,line width=1.25pt]
				(Y) -- (Vtwo);
				
				\node[phaseorange] at (50:2.18)
				{$\le b$};
				
				\draw[
				black!75,
				densely dashed,
				line width=0.9pt
				]
				(Vone) -- (Vtwo)
				node[midway,below=3pt,text=black]
				{$\le 3b$};
				
				\fill (Vone) circle (2.4pt);
				\fill (Vtwo) circle (2.4pt);
				
				\draw[black,fill=white,line width=0.9pt]
				(Y) circle (2.5pt);
				
				\node[above left=2pt] at (Vone)
				{$z_{1,v}$};
				
				\node[above right=2pt] at (Vtwo)
				{$z_{2,v}$};
				
				\node at (0.42,2.08)
				{$y=z_{2,u}\xi_1$};
				
				
				\node at (0,-2.48)
				{$|z_{1,v}-z_{2,v}|\le 2b+b<1$};
				
			\end{scope}
			
		\end{tikzpicture}
		
		\caption{The pointwise control argument in Lemma~\ref{lem:pointwise_control}. (a) Each segment represents a sampled edge copy incident with \(v\). For each successful vector \(z_j\), strictly more than half of these copies have their other endpoint outside \(B_{z_j}\). The two majorities therefore share an edge joining \(v\) to some \(u\notin B_{z_1}\cup B_{z_2}\). (b) The blue arc \(I_u\) contains \(z_{1,u}\) and \(z_{2,u}\), while the orange arc \(J\) contains the phases \(\xi_1\) and \(\xi_2\). Multiplication by \(\xi_1\) and \(z_{2,u}\) rotates the corresponding chords to two chords sharing the endpoint \(y=z_{2,u}\xi_1\). Their lengths are at most \(2b\) and \(b\), respectively, so the dashed chord has length at most \(3b\).}
		\label{fig:pointwise-control}
	\end{figure}
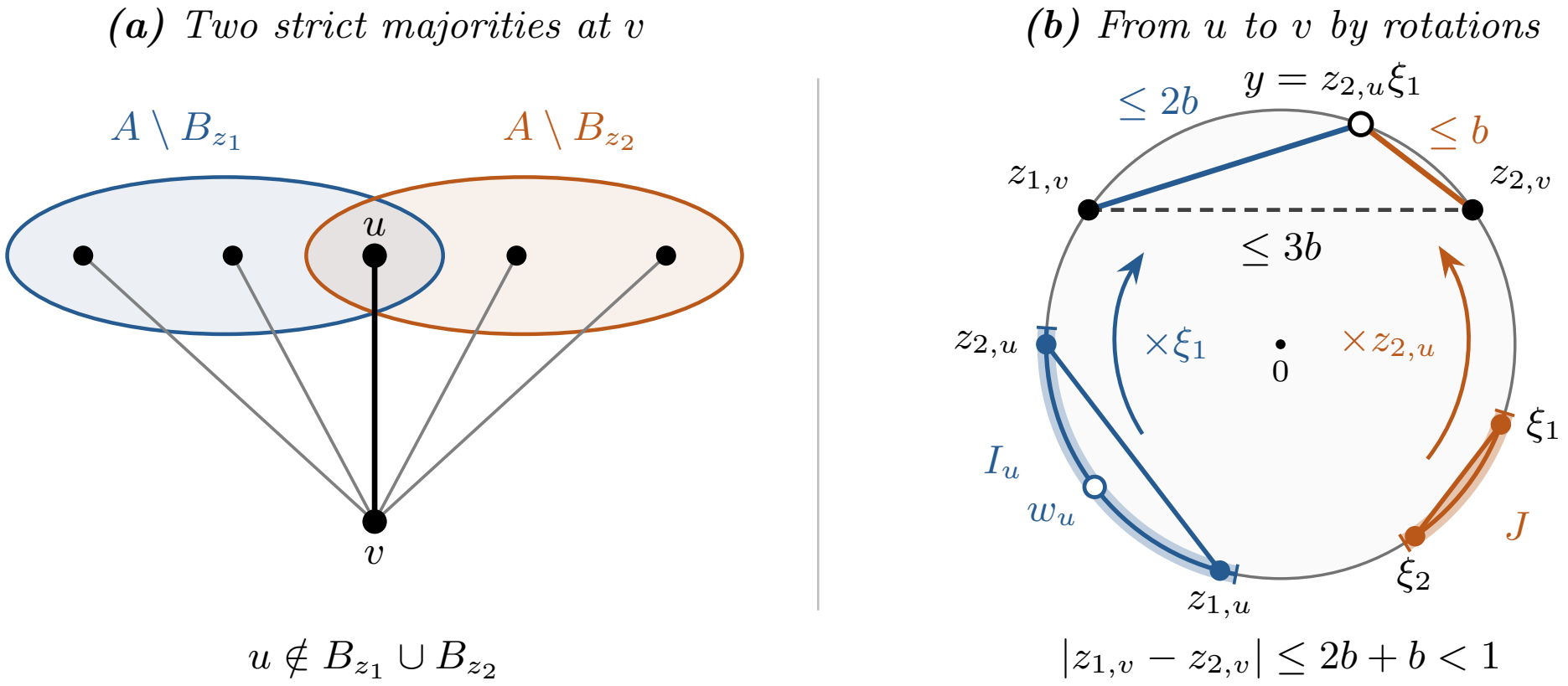
	\begin{proof}
		Set \(b=1/10\). For each \(z\in\mathcal B\), let
		\[
		B_z:=\{u\in A:|z_u-w_u|>b\}
		\]
		be its exceptional set. By our hypothesis, $b^2|B_z|\le\|z-w\|_2^2\le ak/10^4$, so \(|B_z|\le ak/100\).
		
		Choose $m=\lceil C'_aDL_k\rceil$ independent uniform differences $x_1,\ldots,x_m$ from $\cD_E$, with repetitions allowed. Each draw $x_i$ contributes one copy of every edge in $E_{x_i}$. For $z\in\mathcal B$ and $v\in A$, put
		\[
		\begin{aligned}
			Z_i(z,v)
			&:=
			\deg_{E_{x_i}}(v,A\setminus B_z)
			-
			\deg_{E_{x_i}}(v,B_z)\\
			&=
			\deg_{E_{x_i}}(v)
			-
			2\deg_{E_{x_i}}(v,B_z).
		\end{aligned}
		\]
		Thus each incident edge contributes \(+1\) or \(-1\) according to whether its other endpoint lies outside or inside \(B_z\), respectively. We call \(z\) \emph{successful} for the sampled list if
		\[
		\sum_{i=1}^m Z_i(z,v)>0
		\qquad\text{for every }v\in A.
		\]
		In other words, at every vertex \(v\), strictly more than half of the sampled incident edge copies have their other endpoint outside \(B_z\).
		
		We first show that some list makes at least half of the vectors in \(\mathcal B\) successful. Fix \(z\in\mathcal B\) and \(v\in A\). Since \(\deg_E(v,B_z)\le 2|B_z|\), we have
		\[
		\E Z_i(z,v)
		=\frac{\deg_E(v)-2\deg_E(v,B_z)}{M}
		\ge\frac{\deg_E(v)-4|B_z|}{M}
		\ge\frac{ak}{2M}.
		\]
		Moreover, \(|Z_i(z,v)|\le\deg_{E_{x_i}}(v)\le2\), for which
		\[
		\E Z_i(z,v)^2
		\le 2\,\E\deg_{E_{x_i}}(v)
		=\frac{2\deg_E(v)}{M}
		\le\frac{8k}{M}.
		\]
		The centered variables are independent and bounded in absolute value by \(4\). Applying the scalar case of Lemma~\ref{lem:bernstein} with deviation \(mak/(2M)\) gives
		\[
		\Prob\left(\sum_{i=1}^m Z_i(z,v)\le0\right)
		\le 2\exp\left(-c_a\frac{mk}{M}\right).
		\]
		Since \(mk/M\ge C'_aL_k\) and \(|A|\le2k\), a union bound over \(v\in A\) yields
		\[
		\Prob(z\text{ is successful})
		\ge 1-4k\exp\left(-c_a\frac{mk}{M}\right)
		\ge\frac12
		\]
		for \(C'_a\) sufficiently large. By averaging, we may therefore fix a list for which at least half of the vectors in \(\mathcal B\) are successful.
		
		Partition \(\T\) into a fixed number \(q_0\) of disjoint arcs of diameter at most \(b\). For each successful \(z\), record the arc containing \(z[x_i]\) for each \(1\le i\le m\). We claim that this record uniquely determines \(z\).
		
		Suppose that \(z_1,z_2\) are successful and have the same record. Fix \(v\in A\). The two strict majorities of sampled edge copies at \(v\) must intersect, so some sampled edge joins \(v\) to a vertex \(u\notin B_{z_1}\cup B_{z_2}\), as illustrated in Figure~\ref{fig:pointwise-control}(a). Thus \(z_{1,u}\) and \(z_{2,u}\) both lie in the arc
		\[
		I_u:=\{\zeta\in\T:|\zeta-w_u|\le b\},
		\]
		which has diameter at most \(2b\). We thereby transfer this control from \(u\) to \(v\). Suppose that the edge comes from the \(i\)-th draw and put
		\[
		\xi_j:=z_j[v-u],
		\qquad\text{so that}\qquad
		z_{j,v}=z_{j,u}\xi_j
		\quad (j=1,2).
		\]
		Since \(v-u=\pm x_i\), the phases \(\xi_1,\xi_2\) lie either in the common recorded arc or in its complex conjugate. In either case, they belong to a common arc \(J\) of diameter at most \(b\). Put \(y=z_{2,u}\xi_1\). Then multiplication by \(\xi_1\) and \(z_{2,u}\) rotates the two chords in \(I_u\) and \(J\), respectively, to two chords sharing the endpoint \(y\), as illustrated in Figure~\ref{fig:pointwise-control}(b). Since rotations preserve chord lengths, we obtain
		\begin{align*}
			|z_{1,v}-z_{2,v}|
			&\le |z_{1,v}-y|+|y-z_{2,v}|\\
			&=|z_{1,u}-z_{2,u}|+|\xi_1-\xi_2|\\
			&\le 2b+b<1.
		\end{align*}
		As \(v\) was arbitrary, Lemma~\ref{lem:character_separation} yields \(z_1=z_2\).
		
		Thus there are at most \(q_0^m\) successful vectors, where $q_0$ is fixed and $m=O_a(DL_k)$, and hence
		\[
		|\mathcal B|\le 2q_0^m\le\exp(C_aDL_k).
		\qedhere
		\]
	\end{proof}
\end{lemma}

\begin{proof}[Proof of Theorem~\ref{thm:torsion}]
	Set \(\rho=\sqrt a/100\). By Lemma~\ref{lem:character_partition_with_euclidean_diam}, the set \(\cX\) admits a partition \(\mathcal P\) into at most \(\exp(C_{a,\rho}DL_k)\) classes of \(\ell^2\)-diameter at most \(\rho\sqrt{k}\). In each class \(\mathcal B\in\mathcal P\), choose any \(w\in\mathcal B\). Then every \(z\in\mathcal B\) satisfies \(\|z-w\|_2\le \rho\sqrt{k}=\sqrt{ak}/100\), so Lemma~\ref{lem:pointwise_control} gives \(|\mathcal B|\le \exp(C_aDL_k)\). Since \(\rho\) depends only on \(a\), summing over the classes gives
	\[
	|T|=|\cX|
	=\sum_{\mathcal B\in\mathcal P}|\mathcal B|
	\le \exp(C_aDL_k),
	\]
	which proves~\eqref{eq:torsion}.
	
	For the latter part of the theorem, take \(k=|A|\) and let \(E\) consist of all ordered pairs of distinct elements of \(A\). Then \(\deg_E(v)=2(k-1)\ge k\), so we may take \(a=1\), and \(M=|A-A|-1\). Since \(|A-A|\ge k\), we have
	\[
	D=1+\frac{|A-A|-1}{k}\le \frac{2|A-A|}{k}.
	\]
	Substituting into~\eqref{eq:torsion} gives the required estimate.
\end{proof}

Combining~\eqref{eq:homcount} with Theorem~\ref{thm:torsion}, we obtain, under the standing hypotheses on \(A\) and \(E\),
\begin{equation}\label{eq:homcountbound}
	\log|\Hom(U_{2,o}(A),G)|
	\le d_F(A)n+C_aDrL_k
\end{equation}
for every \(o\in A\). This estimate separates the contributions of the free rank and the torsion subgroup, allowing us to apply the dimension bounds from Section~\ref{sec:dimension} according to the degree conditions on \(E\).

\section{Ambient hosts construction and profile counting}\label{sec:hosts}
The fixed-set estimate~\eqref{eq:homcount} counts Freiman maps for a given \(A\), whereas the later profile arguments require a uniform count as \(A\) varies. To this end, in this section we construct presentations of \(U_{2,o}(A)\) with few generators and short relations, in which the image of each \(e_v\) is a sum of at most \(C_a L_k\) generators and their negatives. Taking the images of all such sums under homomorphisms into \(G\) gives ambient hosts without having to specify which sum represents each vertex. For sets with bounded Freiman dimension and a sufficiently dense set of pairs representing few differences, some translate of each set lies in one of these hosts. The resulting host family is the input to the uniform profile approximation in Section~\ref{sec:profileapproximation}.

\begin{definition}[Ambient host]
	Choose integers \(s\ge1\) and \(m\ge0\), and relation vectors \(\lambda_1,\ldots,\lambda_m\in\Z^s\). These data define the abelian group
	\[
	P=\Z^s/\langle\lambda_1,\ldots,\lambda_m\rangle_{\Z}
	\]
	with distinguished generators \(g_i=e_i+\langle\lambda_1,\ldots,\lambda_m\rangle_{\Z}\), where \(e_1,\ldots,e_s\) form a standard basis of \(\Z^s\). For a group homomorphism \(\varphi:P\to G\) and an integer \(R\ge1\), the associated \emph{(ambient) host} is
	\[
	W(P,\varphi,R)
	:=
	\left\{
	\sum_{i=1}^s w_i\varphi(g_i):
	(w_1,\ldots,w_s)\in\Z^s,\ 
	\sum_{i=1}^s|w_i|\le R
	\right\}.
	\]
\end{definition}

We call \(w=(w_1,\ldots,w_s)\in\Z^s\) a \emph{word} and \(\|w\|_1=\sum_i|w_i|\) its length. Thus the host is the image under \(\varphi\) of the set of words of length at most \(R\). Let \(g_1,\ldots,g_s\) be an ordered list of generators of an abelian group \(P\). A word $w$ is said to \emph{represent} \(p\in P\) in these generators if \(p=\sum_{i=1}^s w_i g_i\).

The main result of this section is the following proposition.

\begin{proposition}[Host family]\label{prop:hosts}
	Fix \(k\ge2\), \(0<a\le1\), \(d\ge0\) and \(0\le M\le4k^2\), and recall that \(D=1+M/k\). Let \(\cA\) be the family of nonempty sets \(A\subseteq G\) with \(|A|\le2k\) and \(d_F(A)\le d\) for which there is a set \(E\) of ordered pairs of distinct elements of \(A\) satisfying
	\[
	\min_{v\in A}\deg_E(v)\ge ak,
	\qquad
	|\cD_E|\le M.
	\]
	Then there is a family \(\cH\) of ambient hosts such that
	\begin{equation}\label{eq:hostcount}
		\log|\cH|\le dn+C_aD(rL_k+L_k^4)
	\end{equation}
	and that every \(A\in\cA\) has a translate contained in some \(W\in\cH\), which satisfies
	\begin{equation}\label{eq:hostsize}
		\log(2|W|)\le C_aL_k^2.
	\end{equation}
\end{proposition}

\subsection{Short presentations and relation lattices}
We retain the notation and hypotheses of~\eqref{eq:dense-pair-hypotheses}. Lemma~\ref{lem:shortwords} constructs a small generating set in which every vertex class has a short word representation. These representations control host size and the lengths of the defining relations after a change of generators. Lemma~\ref{lem:relations} bounds the number of relations needed to generate the full relation lattice.

\begin{lemma}[Short generators of $U_2(A)$]\label{lem:shortwords}
	Under the standing hypotheses on \(A\) and \(E\), we let \(I\subseteq\cD_E\) be any set supplied by Lemma~\ref{lem:spectral} with \(\gamma=a/8\). There is an ordered list \(h_1,\ldots,h_s\) of generators of \(U_2(A)\), with
	\[
	s\le C_aDL_k,
	\]
	such that each \(h_i\) is either some \(\bar e_c\) with \(c\in A\), or some \(g_x\) defined by~\eqref{eq:universal-difference} with \(x\in I\). Moreover, for every \(v\in A\), there is a word \(w(v)=(w_1(v),\ldots,w_s(v))\in\Z^s\) with length at most $C_aL_k$ representing \(\bar e_v\) in $h_1,\ldots,h_s$.
	\begin{proof}
		Let \(q\) be the sampling parameter in Lemma~\ref{lem:spectral} for \(\gamma=a/8\), and let \(H\) be the underlying simple graph of \(E_I\). For \(\varnothing\neq U\subseteq A\), write \(N_H[U]\) for its closed neighborhood in \(H\). For \(u,v\in A\), we use the standard notion of \(\operatorname{dist}_H(u,v)\) for the length of a shortest path between them in \(H\), with \(\operatorname{dist}_H(u,v)=\infty\) if no such path exists. For \(c\in A\) and an integer \(r\ge0\), the ball of radius \(r\) about \(c\) is $B_H(c,r):=\{v\in A:\operatorname{dist}_H(c,v)\le r\}$.
		
		We first show that
		\begin{equation}\label{eq:small.expand}
			|N_H[U]|\ge(1+a/20)|U|
			\qquad
			\left(\varnothing\ne U\subseteq A,\ |U|\le ak/4\right).
		\end{equation}
		By the minimum-degree assumption, we have
		\[
			e_E(U,A\setminus U)
			=\sum_{u\in U}\deg_E(u)-2e_E(U)
			\ge ak|U|-2|U|(|U|-1)
			\ge \frac{ak}{2}|U|.
		\]
		Therefore, using~\eqref{eq:samplelap} and~\eqref{eq:cut-laplacian}, we obtain
		\[
			e_{E_I}(U,A\setminus U)
			=\one_U\trans\cL_I\one_U
			\ge q\,e_E(U,A\setminus U)
			-\frac{aqk}{8}|U|
			\ge\frac{aqk}{4}|U|.
		\]
		On the other hand, every edge counted by $e_{E_I}(U,A\setminus U)$ has its outside endpoint in $N_H[U]\setminus U$, which yields
		\[
		e_{E_I}(U,A\setminus U)
		\le
		\sum_{v\in N_H[U]\setminus U}\deg_{E_I}(v)
		\le5qk\,|N_H[U]\setminus U|.
		\]
		Combining the last two bounds proves~\eqref{eq:small.expand}.
		
		Set
		\[
		R:=\left\lceil
		\frac{\log(2k)}{\log(1+a/20)}
		\right\rceil.
		\]
		We claim that every ball $B_H(c,R)$ has more than $ak/4$ vertices. This is immediate if $ak/4<1$, since the ball contains $c$. If $ak/4\ge1$ and $|B_H(c,R)|\le ak/4$, then~\eqref{eq:small.expand} applies successively to all smaller balls and gives
		\[
		|B_H(c,R)|
		\ge(1+a/20)^R
		\ge2k
		>ak/4,
		\]
		a contradiction.
		
		Now choose a maximal collection of pairwise disjoint balls of radius $R$, and let \(C\subseteq A\) be their centers. Since each ball has more than \(ak/4\) vertices, whereas \(|A|\le2k\), a sphere packing bound yields $|C|\le2k/(ak/4)=8/a$. By maximality, the radius-\(R\) ball centered at any \(v\in A\) intersects one of the chosen balls, say \(B_H(c,R)\) with \(c\in C\). This means there are paths of length at most \(R\) from \(v\) and \(c\) to a common vertex, and consequently
		\[
		\operatorname{dist}_H(v,c)\le2R.
		\]
		List the above elements \(\bar e_c\), \(c\in C\) and include \(g_x\), \(x\in I\) to form \(h_1,\ldots,h_s\). By~\eqref{eq:samplelap}, we have
		\[
		s\le |C|+|I|
		\le \frac8a+4c_{a/8}DL_k
		=O_a(DL_k).
		\]
		For each \(v\in A\), choose a path \(c=v_0,v_1,\ldots,v_\ell=v\) with \(c\in C\) and \(\ell\le2R\). By the definition of $H$, each edge of this path belongs to some \(E_{x_j}\), \(x_j\in I\). Hence, by~\eqref{eq:universal-difference} we see that $\bar e_{v_j}-\bar e_{v_{j-1}}=\varepsilon_jg_{x_j}$ for some $\varepsilon_j\in\{-1,1\}$. Summing along the path then yields
		\[
		\bar e_v=\bar e_c+\sum_{j=1}^{\ell}\varepsilon_jg_{x_j}.
		\]
		After collecting coefficients, this gives a word of length at most \(1+\ell\le1+2R=O_a(L_k)\). Since the elements \(\bar e_v\) generate \(U_2(A)\), the listed \(h_i\) generate it as well. This proves the lemma.
	\end{proof}
\end{lemma}

The relations must generate the full integer lattice, since passing to a proper sublattice can change the torsion of the quotient. The next lemma bounds the size of a generating subcollection.
\begin{lemma}[Short generators of relation lattices]\label{lem:relations}
	Let $\Lambda\le\Z^s$ be generated by a collection of vectors of $\ell^1$-norm at most $B$, where $B\ge2$. Then some subcollection of at most $s(1+\log_2 B)$ vectors generates $\Lambda$.
    \begin{proof}
    	Let \(h=\rank\Lambda\). The claim is immediate if \(h=0\). Otherwise, choose \(h\) coordinates such that projection \(\pi:\Z^s\to\Z^h\) is injective on \(\operatorname{span}_{\Q}\Lambda\). List the vectors in the given generating collection as the columns of a matrix, and let \(A\) be the matrix of their projections under \(\pi\). These columns generate the full-rank lattice \(\pi\Lambda\subseteq\Z^h\).
    	
    	Choose \(h\) linearly independent columns, indexed by \(\tau\). By~\cite[Theorem~1]{aliev2022sparse}, some subcollection of columns indexed by \(\gamma\supseteq\tau\) still generates \(\pi\Lambda\), with
    	\[
    	|\gamma|
    	\le h+\Omega_h\!\left(
    	\frac{|\det A_\tau|}{\gcd(A)}
    	\right),
    	\]
    	where $\Omega_h(z)\leq\log_2 z$ for every $z\in\Z_{>0}$. Since each column of \(A\) has Euclidean norm at most \(B\), Hadamard's inequality and \(\gcd(A)\ge1\) yield $|\det A_\tau|/\gcd(A)\le B^h$. Consequently, we obtain
    	\[
    	|\gamma|\le h+h\log_2 B\le s(1+\log_2 B).
    	\]
    	Since the projection \(\pi\) is injective on \(\operatorname{span}_{\Q}\Lambda\), the corresponding original vectors generate \(\Lambda\). This proves the lemma.
    \end{proof}
\end{lemma}

\subsection{Changing generators and counting the hosts}
We now rewrite the defining relations of \(U_{2,o}(A)\) in terms of a new set of generators.

\begin{lemma}[Presentation of $U_2(A)$]\label{lem:substitution}
	Fix \(o\in A\), and let \(\pi_o:\Z[A]\to U_{2,o}(A)\) be the quotient map. Suppose that \(p_1,\ldots,p_s\in\Z[A]\) are such that their images under \(\pi_o\) generate \(U_{2,o}(A)\). For each \(v\in A\), choose a word \(w_v\in\Z^s\) representing \(\pi_o(e_v)\) in these generators. For \(p=\sum_{v\in A}c_ve_v\), write
	\[
	p(w):=\sum_{v\in A}c_vw_v.
	\]
	Then \(U_{2,o}(A)\) has an abelian presentation on generators \(y_1,\ldots,y_s\) with relations
	\begin{equation}\label{eq:substitution}
		\begin{aligned}
			w_o&=0,\\
			w_u-w_v-w_{u'}+w_{v'}&=0
			&&(u-v=u'-v',\ u,v,u',v'\in A),\\
			y_i&=p_i(w)
			&&(1\le i\le s).
		\end{aligned}
	\end{equation}
	Moreover, if \(\|p_i\|_1\le2\) for all \(i\) and \(\|w_v\|_1\le R\) for all \(v\in A\), where \(R\ge1\), then every relation in~\eqref{eq:substitution} has length at most \(4R\).
	\begin{proof}
		Let \(P\) be the group defined by~\eqref{eq:substitution}. By the choice of the words \(w_v\), the assignment \(y_i\mapsto\pi_o(p_i)\) defines a homomorphism \(P\to U_{2,o}(A)\). Conversely, since
		\[
		\ker\pi_o=\Lambda_2(A)+\Z e_o,
		\]
		the first two lines of~\eqref{eq:substitution} ensure that \(\pi_o(e_v)\mapsto w_v\) defines a homomorphism \(U_{2,o}(A)\to P\). The two maps are inverse to each other by the choice of \(w_v\) and the last line of~\eqref{eq:substitution}.
		
		The lengths of the relations in the three lines are at most \(R\), \(4R\) and \(1+2R\), respectively, proving the last assertion.
	\end{proof}
\end{lemma}

\begin{proof}[Proof of Proposition~\ref{prop:hosts}]
	If \(\cA\) is empty, we may take \(\cH=\{\{0\}\}\). Otherwise, put
	\[
	s_0=\lceil C_aDL_k\rceil,
	\qquad
	R=\lceil C_aL_k\rceil,
	\]
	where the constant \(C_a\) is sufficiently large.
	
	\step{Constructing short presentations.}
	For each \(A\in\cA\), fix \(o\in A\). By Lemma~\ref{lem:shortwords}, there is an ordered list \(h_1,\ldots,h_s\) of generators of \(U_2(A)\), with \(s\le s_0\), such that each \(\bar e_v\) is represented by a word \(w_v\) of length at most \(R\).
	
	We notice that each \(h_i\) is the image of a vector \(p_i\in\Z[A]\) of length at most two. Indeed, we may take \(p_i=e_c\) if \(h_i=\bar e_c\), and \(p_i=e_u-e_v\) if \(h_i=g_x\), where \(u-v=x\). Passing to \(U_{2,o}(A)\) preserves these representations. Therefore, applying Lemma~\ref{lem:substitution} we obtain a presentation of \(U_{2,o}(A)\) with all relations of length at most \(4R\). By Lemma~\ref{lem:relations}, we may retain at most
	\[
	m_0:=\left\lceil s_0(1+\log_2(4R))\right\rceil
	\]
	of these relations without changing their integral span. Meanwhile, let \(\cP\) be the collection of presentations of $U_{2,o}(A)$ obtained in this way as \(A\) varies over \(\cA\).
	
	\step{Constructing the host family.}
	To this end, for each presentation \(P\in\cP\), we take the images of all words of length at most \(R\) under every homomorphism from \(P\) to \(G\). More precisely, set
	\[
	\cH:=
	\bigl\{W(P,\varphi,R):
	P\in\cP,\ \varphi\in\Hom(P,G)\bigr\}.
	\]
	We show that every \(A\in\cA\) has a translate contained in some member of \(\cH\). To see this, fix \(A\in\cA\) and let \(P\in\cP\) be its corresponding presentation with generators \(g_1,\ldots,g_s\). Since by Lemma~\ref{lem:substitution} we have \(P\cong U_{2,o}(A)\), and each \(v\in A\) satisfies
	\[
	\pi_o(e_v)=\sum_{i=1}^s w_i(v)g_i,
	\qquad
	\sum_{i=1}^s|w_i(v)|\le R.
	\]
	As we observe in Subsection~\ref{sec:universal}, the normalized inclusion \(v\mapsto v-o\) induces a homomorphism \(\varphi:P\to G\) satisfying \(\varphi(\pi_o(e_v))=v-o\). Consequently, for every \(v\in A\),
	\[
	v-o
	=\varphi(\pi_o(e_v))
	=\sum_{i=1}^s w_i(v)\varphi(g_i)
	\in W(P,\varphi,R),
	\]
	which implies \(A-o\subseteq W(P,\varphi,R)\).
	
	Every word of length at most \(R\) can be written as a sum of \(R\) terms, each of which is zero or a signed generator. Since \(D\le1+4k\), we have \(\log(2s_0+1)=O_a(L_k)\). Consequently, every \(W\in\cH\) satisfies
	\[
	\log(2|W|)
	\le\log 2+R\log(2s_0+1)
	\le C_aL_k^2,
	\]
	proving~\eqref{eq:hostsize}.
	
	\step{Counting the hosts.}
	A presentation in $\cP$ is determined by its number $s\le s_0$ of generators and a list of at most $m_0$ relation vectors. Pad the list with zero vectors to length $m_0$. Since each relation vector has length at most $4R$, it has at most $(2s_0+1)^{4R}$ possible values. Therefore
	\[
	\log|\cP|
	\le\log s_0+4Rm_0\log(2s_0+1)
	\le C_aDL_k^4,
	\]
	where we used $m_0=O_a(DL_k^2)$.
	
	Finally, each \(P\in\cP\) is isomorphic to \(U_{2,o}(A)\) for some \(A\in\cA\). Since \(d_F(A)\le d\), it follows from~\eqref{eq:homcountbound} that
	\[
	\log|\Hom(P,G)|\le dn+C_aDrL_k.
	\]
	Combining the two estimates above yields
	\[
	\log|\cH|
	\le\log|\cP|+\max_{P\in\cP}\log|\Hom(P,G)|
	\le dn+C_aD(rL_k+L_k^4),
	\]
	which proves~\eqref{eq:hostcount}.
\end{proof}

\section{Uniform approximation of difference profiles}\label{sec:profileapproximation}
The edge count between two sets depends only on their difference profile. We now construct uniform families of approximations to the difference profiles, whose translation invariance allows us to utilize the ambient hosts from Section~\ref{sec:hosts}.

Throughout this section, we fix \(k\ge2\), \(1/2\le t\le k\) and \(0<\eta<1/10\). Consider sets \(A,B\subseteq G\) with \(|A|,|B|\le k\), and write \(R=r_{A,B}\). We call a difference \(x\) \emph{popular at scale \(t\)} if \(R(x)\ge t\). Since \(R(x)\le k\), it is convenient to express the popularity threshold relative to \(k\) by writing
\[
t=\frac{k}{K},\qquad 1\le K\le2k.
\]
The parameter \(K\) also controls the number of popular differences. Indeed, since \(\sum_{x\in G}R(x)=|A||B|\le k^2\), we have $|\{x\in G:R(x)\ge t\}|\le k^2/t=kK$.

Our aim is to construct a small family \(\cF\) of functions \(f:G\to\R\) such that every difference profile \(R\) under consideration admits an approximation \(f\in\cF\) satisfying
\begin{equation}\label{eq:approx}
	|f(x)-R(x)|\le\eta\max\{t,R(x)\}
	\qquad(x\ne0).
\end{equation}
Thus we require relative error at most \(\eta\) on popular differences and absolute error at most \(\eta t\) elsewhere. The family \(\cF\) works simultaneously for all pairs under consideration and be chosen independently of the random generating set \(S\).

We construct two such families in this section. Lemma~\ref{lem:approx_fourier_host} uses Fourier approximation on the ambient hosts constructed in Section~\ref{sec:hosts}, while Lemma~\ref{lem:approx_sampling} samples the vertices of \(A\) and \(B\) directly. Lemma~\ref{lem:approx_fourier_host} gives a better bound for small \(K\), and Lemma~\ref{lem:approx_sampling} for large \(K\). Combining the two estimates will enable us to control the approximation cost across all multiplicity scales.

The structural assumptions that we will use are collected in the following definition.

\begin{definition}[Admissible pair]\label{def:admissible}
	Let
	\[
	0<a\le1,\qquad b>0,\qquad d\ge0,\qquad 0\le M\le4k^2.
	\]
	An ordered pair $(A,B)$ of nonempty subsets of $G$ is
	\emph{admissible at scale $t$ with parameters $(a,b,d,M)$}
	if $|A|,|B|\le k$, either $A=B$ or $A\cap B=\varnothing$,
	and, writing $\cC=A\cup B$, there is a set
	\[
	E\subseteq\{(u,v)\in A\times B:u\ne v\}
	\]
	such that
	\begin{equation}\label{eq:admissible}
		\begin{gathered}
			d_F(\cC)\le d,\qquad |\cD_E|\le M,\\
			\min_{v\in\cC}\deg_E(v)\ge ak,\qquad
			|E_x|\ge bt\quad(x\in\cD_E).
		\end{gathered}
	\end{equation}
\end{definition}

The degree and difference-count assumptions are those used
in Sections~\ref{sec:torsion} and~\ref{sec:hosts}, applied to
$\cC=A\cup B$. The lower bound on $|E_x|$ is an additional
multiplicity condition needed for vertex sampling.
The profile being approximated is the full profile $r_{A,B}$,
which counts every ordered pair in $A\times B$.

For the rest of this section, fix the parameters
$a,b,d,M$ in Definition~\ref{def:admissible}, and put
$D=1+M/k$.
We construct two approximation families.
Lemma~\ref{lem:approx_fourier_host} uses Fourier averages on a
fixed host, and Lemma~\ref{lem:approx_sampling} uses direct vertex
sampling. Their bounds are effective in different ranges of
$K$, and their combination gives the uniform estimate needed
in the later arguments.

\subsection{Fourier approximation on a fixed host}
Suppose that \(A,B\subseteq G\) are contained in a fixed ambient host \(W\). A direct Fourier approximation would require us to specify characters from the full dual group of \(G\), with \(N\) choices for each character. To reduce this cost, we first construct a short list of characters that works simultaneously for all pairs of subsets of \(W\). Each individual difference profile can then be approximated using only a few characters from that list.

\begin{lemma}[Approximation by Fourier averages on host]\label{lem:approx_fourier_host}
	Let \(W\subseteq G\) be nonempty with \(\log(2|W|)\le C_0L_k^2\). Then there is a family \(\cF(W,t)\) of real-valued functions on \(G\), supported on \(W-W\), such that for every pair \(A,B\subseteq W\) with \(|A|,|B|\le k\), the difference profile \(R=r_{A,B}\) admits an approximation \(f\in\cF(W,t)\) satisfying~\eqref{eq:approx}. Moreover,
	\begin{equation}\label{eq:fourierlogcard}
		\log|\cF(W,t)|\le C_{\eta,C_0}K^2L_k^3.
	\end{equation}
	\begin{proof}
		\emph{Approximate Fourier inversion.}
		Let \(\widehat G\) denote the character group of \(G\). By character orthogonality, we have
		\[
		\frac1N\sum_{\chi\in\widehat G}\chi(y)
		=\ind{y=0}
		\qquad(y\in G).
		\]
		We first approximate this average on \((W-W)-(W-W)\) using a small sample of characters. To this end, put \(Q=2|W|\) and choose $m=\lceil C_\eta k^4\log(2Q)\rceil$ independent uniform characters \(\chi_1,\ldots,\chi_m\) from \(\widehat G\). For each \(y\in G\), let
		\[
		\mu_m(y):=\frac1m\sum_{j=1}^m\chi_j(y)
		\]
		be the sample mean of the character values at \(y\). Then \(\mu_m(0)=1\), while for every \(y\ne0\),
		\[
		\E\mu_m(y)=\E\chi_j(y)=0.
		\]
		
		Fix \(y\ne0\). The random variables \(\operatorname{Re}\chi_j(y)\), \(1\le j\le m\), are independent, have mean zero and take values in \([-1,1]\). Hence Hoeffding's inequality~\cite[Theorem~2]{hoeffding} gives, for every \(u>0\), $\Prob\bigl(|\operatorname{Re}\mu_m(y)|>u\bigr)\le2\exp\left(-mu^2/2\right)$. The same bound holds for \(\operatorname{Im}\mu_m(y)\). Therefore, applying a union bound we find that
		\[
		\Prob\left(|\mu_m(y)|>\frac{\eta}{8k^2}\right)
		\le \Prob\bigl(|\operatorname{Re}\mu_m(y)|>\frac{\eta}{8\sqrt{2}k^2}\bigr)+\Prob\bigl(|\operatorname{Im}\mu_m(y)|>\frac{\eta}{8\sqrt{2}k^2}\bigr)\le 4\exp\left(-\frac{m\eta^2}{256k^4}\right).
		\]
		Since \(|(W-W)-(W-W)|\le |W|^4\le Q^4\), another union bound yields, for \(C_\eta\) sufficiently large, a fixed list of characters $\chi_1,\ldots,\chi_m$ satisfying
		\begin{equation}\label{eq:smallbias}
			|\mu_m(y)|\le\frac{\eta}{8k^2}
			\qquad\bigl(0\ne y\in(W-W)-(W-W)\bigr).
		\end{equation}
		
		Consider the list of characters obtained above. Fix \(A,B\subseteq W\) with \(|A|,|B|\le k\), and put
		\[
		a_j=\sum_{u\in A}\chi_j(u),
		\qquad
		b_j=\sum_{v\in B}\chi_j(v).
		\]
		For \(x\in W-W\), define
		\begin{equation}\label{eq:localinversion}
			F(x):=\frac1m\sum_{j=1}^m a_j\overline{b_j}\,\overline{\chi_j(x)}=\sum_{u\in A,\,v\in B}\mu_m(u-v-x).
		\end{equation}
		Since \(\mu_m(0)=1\), each pair \((u,v)\) with \(u-v=x\) contributes one to the last sum. For every other pair, \(u-v-x\) is a nonzero element of \((W-W)-(W-W)\), so its contribution has absolute value at most \(\eta/(8k^2)\) by~\eqref{eq:smallbias}. Consequently,
		\[
		|F(x)-r_{A,B}(x)|
		\le \frac{\eta}{8k^2}|A||B|
		\le\frac{\eta}{8}.
		\]
		
		\step{A short average for the given pair.}
		Now we seek to approximate \(F\) by a short average of functions from the fixed list
		\[
		\cL:=\{0\}\cup
		\{4k\theta\overline{\chi_j}:
		1\le j\le m,\ \theta\in\{1,-1,i,-i\}\}.
		\]
		To this end, we first show that \(F\) is a convex combination of functions in \(\cL\). Write \(c_j:=a_j\overline{b_j}=\alpha_j+i\beta_j\), where \(\alpha_j,\beta_j\in\R\), and put
		\[
		U_j=4k\operatorname{sgn}(\alpha_j)\overline{\chi_j},
		\qquad
		V_j=4ki\operatorname{sgn}(\beta_j)\overline{\chi_j}.
		\]
		Then \(U_j,V_j\in\cL\), and~\eqref{eq:localinversion} becomes
		\begin{equation}\label{eq:convexcombination}
			F(x)=\sum_{j=1}^m
			\left(
			\frac{|\alpha_j|}{4km}U_j(x)
			+\frac{|\beta_j|}{4km}V_j(x)
			\right).
		\end{equation}
		We show that the coefficients in this expression sum to at most one.
		
		In fact, applying the preceding approximation at \(x=0\) to the pairs \((A,A)\) and \((B,B)\), and noting that \(r_A(0)=|A|\) and \(r_B(0)=|B|\), we obtain $\max\left\{\sum_{j=1}^m|a_j|^2,\sum_{j=1}^m|b_j|^2\right\}\le(k+\eta/8)m$. Hence, by the Cauchy--Schwarz inequality, $\sum_{j=1}^m|c_j|\le\sqrt{\left(\sum_{j=1}^m|a_j|^2\right)\left(\sum_{j=1}^m|b_j|^2\right)}\le2km$. Consequently,
		\[
		\frac1{4km}\sum_{j=1}^m
		\bigl(|\alpha_j|+|\beta_j|\bigr)
		\le\frac1{2km}\sum_{j=1}^m|c_j|
		\le1.
		\]
		Thus~\eqref{eq:convexcombination} expresses \(F\) as a convex combination of functions in \(\cL\), with the remaining weight assigned to the zero function.
		
		To sample from this convex combination, regard each of the \(2m\) terms in~\eqref{eq:convexcombination} as a distinct outcome, with probability equal to its coefficient. Let \(Y\) be the corresponding function \(U_j\) or \(V_j\), and take \(Y=0\) with the remaining probability. Then
		\[
		|Y(x)|\le4k,
		\qquad
		\E Y(x)=F(x).
		\]
		Notice that the distribution of \(Y\) depends on \(A\) and \(B\), and the list \(\cL\) of possible functions is fixed.
		
		Take \(h=\lceil C'_\eta K^2\log(2Q)\rceil\) independent copies \(Y_1,\ldots,Y_h\) of \(Y\), and put
		\[
		f(x)=\frac1h\sum_{i=1}^h\operatorname{Re}Y_i(x)
		\qquad(x\in W-W).
		\]
		For each fixed \(x\in W-W\), the summands take values in \([-4k,4k]\) and have mean \(\operatorname{Re}F(x)\). Hence Hoeffding's inequality gives
		\[
		\Prob\left(
		|f(x)-\operatorname{Re}F(x)|>\frac{\eta t}{2}
		\right)
		\le
		2\exp\left(-\frac{h\eta^2t^2}{128k^2}\right).
		\]
		Since \(K=k/t\) and \(|W-W|\le Q^2\), a union bound shows that, for \(C'_\eta\) sufficiently large, some choice of \(Y_1,\ldots,Y_h\) satisfies $|f(x)-\operatorname{Re}F(x)|\le\eta t/2$ for all $x\in W-W$. For this choice, we have
		\begin{equation*}
			|f(x)-r_{A,B}(x)|
			\le |f(x)-\operatorname{Re}F(x)|
			+|F(x)-r_{A,B}(x)|
			\le\frac{\eta t}{2}+\frac{\eta}{8}
			\le\eta t,
		\end{equation*}
		where the last inequality follows from \(t\ge1/2\). Extending \(f\) by zero outside \(W-W\), where \(r_{A,B}\) also vanishes, gives the same bound on all of \(G\). In particular, \(f\) satisfies~\eqref{eq:approx}.
		
		Taking all possible choices of the \(h\) sampled functions, we define
		\[
		\cF(W,t):=
		\left\{
		x\mapsto\frac{\ind{x\in W-W}}{h}
		\sum_{i=1}^h\operatorname{Re}g_i(x):
		(g_1,\ldots,g_h)\in\cL^h
		\right\}.
		\]
		By the preceding argument, this family contains the required approximation for every pair \(A,B\subseteq W\) with \(|A|,|B|\le k\). Since \(\log(2|W|)\le C_0L_k^2\), we have $h=O_{\eta,C_0}(K^2L_k^2)$ and $\log(4m+1)=O_{\eta,C_0}(L_k)$. Consequently,
		\[
		\log|\cF(W,t)|
		\le h\log|\cL|
		\le h\log(4m+1)
		\le C_{\eta,C_0}K^2L_k^3,
		\]
		which proves~\eqref{eq:fourierlogcard}.
	\end{proof}
\end{lemma}

\subsection{Approximation via sampling vertices}
The Fourier bound grows quadratically in $K$. For larger $K$, we use direct vertex sampling. Given an admissible pair $(A,B)$, form $X\subseteq A$ and $Y\subseteq B$ by including each vertex independently with probability $q$. When $A=B$, use two independent copies of the vertex set. Then
\[
\E r_{X,Y}(x)=q^2r_{A,B}(x),
\]
which suggests the use of approximation $q^{-2}r_{X,Y}$.

We choose the samples so that the classes of the sampled vertices generate $U_2(A\cup B)$ and every vertex class has a short representation in these generators. The presentation lemmas from Section~\ref{sec:hosts} then allow us to count the sampled profiles using the dimension and torsion bounds for the full set $A\cup B$.

\begin{lemma}[Approximation by sampling vertices]\label{lem:approx_sampling}
	There is a family \(\cF\) of real-valued functions on \(G\) such that for every admissible pair \((A,B)\), the difference profile \(R=r_{A,B}\) admits an approximation \(f\in\cF\) satisfying~\eqref{eq:approx}. Moreover,
	\begin{equation*}
		\log|\cF|
		\le dn+C_{a,b,\eta}
		\bigl(DrL_k+\sqrt{kK}\,L_k^{3/2}\bigr).
	\end{equation*}
\end{lemma}

\begin{proof}
	If there are no admissible pairs, we may take \(\cF=\{0\}\). Otherwise, put
	\[
	\eta_0=\min\{\eta,b/2\},
	\qquad
	q=\min\left\{1,\sqrt{\frac{C_1L_k}{t}}\right\},
	\]
	where \(C_1\) is a sufficiently large constant depending only on \(a\), \(b\) and \(\eta\).
	
	\step{Choosing the sampled family.}
	Fix an admissible pair \((A,B)\) and choose \(E\) as in~\eqref{eq:admissible}. Form \(X\subseteq A\) and \(Y\subseteq B\) by including each vertex independently with probability \(q\). When \(A=B\), we sample from two independent copies of the same vertex set. Put \(Z=X\cup Y\) and
	\[
	f:=q^{-2}r_{X,Y}.
	\]
	We show that some choice of \(X\) and \(Y\) gives an approximation \(f\) satisfying~\eqref{eq:approx} and has the following additional properties:
	\begin{itemize}
		\item \(\cD_E\subseteq X-Y\);
		\item every vertex of \(\cC\) has a neighbor in \(Z\)
		in the multigraph defined by \(E\);
		\item \(|Z|\le8qk\).
	\end{itemize}
	If \(q=1\), all these properties hold deterministically. Suppose that \(q<1\). For each fixed \(x\in G\), the ordered pairs \((u,v)\in A\times B\) with \(u-v=x\) have distinct first coordinates and distinct second coordinates. Thus they form a matching between the two copies of the vertex sets. Each pair belongs to \(X\times Y\) with probability \(q^2\), independently of the other pairs of difference \(x\). Consequently,
	\[
	r_{X,Y}(x)\sim\Bin(R(x),q^2).
	\]
	Write \(H_x=\max\{t,R(x)\}\). Since \(r_{X,Y}(x)\) has mean \(q^2R(x)\) and variance at most \(q^2R(x)\), the scalar case of Lemma~\ref{lem:bernstein}, with deviation \(q^2\eta_0H_x\), gives
	\begin{equation*}
		\Prob\bigl(|f(x)-R(x)|>\eta_0H_x\bigr)
		\le 2\exp\left(
		-\frac{q^2\eta_0^2H_x^2}
		{2(R(x)+\eta_0H_x/3)}
		\right)
		\le 2\exp\left(-\frac{\eta_0^2q^2t}{3}\right).
	\end{equation*}
	Both \(f\) and \(R\) vanish outside \(A-B\), which has size at most \(k^2\). Hence, except with probability at most \(2k^2\exp(-\eta_0^2q^2t/3)\), we have
	\begin{equation}\label{eq:sampleapproxerror}
		|f(x)-R(x)|\le\eta_0\max\{t,R(x)\}
		\qquad(x\in G).
	\end{equation}
	Since \(\eta_0\le\eta\), this implies~\eqref{eq:approx}. Moreover, for every \(x\in\cD_E\), we have \(R(x)\ge|E_x|\ge bt\), so our choice of \(\eta_0\) gives
	\[
	\eta_0\max\{t,R(x)\}\le\frac12R(x).
	\]
	It follows from~\eqref{eq:sampleapproxerror} that \(f(x)\ge R(x)/2>0\), and hence \(x\in X-Y\). This proves the first additional property.
	
	For the second property, notice that every vertex of \(\cC\) has at least \(ak/2\) distinct neighbors, since each edge has multiplicity at most two. Each neighbor belongs to \(Z\) with probability at least \(q\), independently of the other neighbors. Thus the probability that a given vertex has no neighbor in \(Z\) is at most $(1-q)^{ak/2}\le\exp(-aqk/2)$. A union bound over \(\cC\) gives a failure probability of at most \(2k\exp(-aqk/2)\).
	
	Finally, since $\E|Z|\le\E|X|+\E|Y|=q(|A|+|B|)\le2qk$, Markov's inequality gives \(\Prob(|Z|>8qk)\le1/4\). Since \(qk\ge q^2t=C_1L_k\), we may choose \(C_1\) sufficiently large that
	\[
	2k^2\exp(-\eta_0^2q^2t/3)
	+2k\exp(-aqk/2)+\frac14<1.
	\]
	This means some choice of \(X\) and \(Y\) has all the required properties.
	
	For each admissible pair, we fix one such choice of \(X\) and \(Y\), and let \(\cF\) consist of the functions \(q^{-2}r_{X,Y}\) so obtained. Then it remains to bound \(|\cF|\).
	
	\step{A short presentation on the sampled vertices.}
	We first show that every \(\bar e_u\), \(u\in\cC\), can be represented by a word of length at most three in the elements \(\bar e_z\), \(z\in Z\). This is immediate if \(u\in Z\). Otherwise, choose a neighbor \(v\in Z\) of \(u\) in the multigraph defined by \(E\). Since one of \(u-v\) and \(v-u\) belongs to \(\cD_E\), and $\cD_E\subseteq X-Y\subseteq Z-Z$, there exist \(z,z'\in Z\) such that \(u-v=z-z'\). By~\eqref{eq:universal-difference}, we therefore have
	\[
	\bar e_u=\bar e_v+\bar e_z-\bar e_{z'}
	\qquad\text{in }U_2(\cC),
	\]
	as required.
	
	Write \(Z=\{z_1,\ldots,z_s\}\) and fix \(o=z_1\). Passing to \(U_{2,o}(\cC)\) preserves the above representations. In particular, the images of \(e_{z_1},\ldots,e_{z_s}\) generate \(U_{2,o}(\cC)\). Applying Lemma~\ref{lem:substitution} with \(p_i=e_{z_i}\), we obtain a presentation \(P\cong U_{2,o}(\cC)\) on \(s\) generators \(g_1,\ldots,g_s\), with all relations of length at most \(4\cdot3=12\). Hence, by Lemma~\ref{lem:relations}, we may retain at most \(s(1+\log_2 12)\le5s\) of these relations without changing their integral span. Thus $P$ presents $U_{2,o}(\cC)$, and the dimension and torsion bounds for the full set $\cC$ remain available in the profile count.
	
	\step{Counting the sampled profiles.}
	To recover the sampled profile, we record, in addition to the above presentation \(P\), the two index sets
	\[
	I=\{i:z_i\in X\},
	\qquad
	J=\{i:z_i\in Y\}.
	\]
	We call the resulting triple \((P,I,J)\) a \emph{marked presentation}. By the translation invariance of difference profiles, we have
	\[
	q^{-2}r_{X,Y}=q^{-2}r_{X-o,Y-o}.
	\]
	Thus the marked presentation together with the homomorphism \(\varphi:P\to G\) induced by $v\mapsto v-o$ determines the approximating function, without having to specify the vertices in \(\cC\setminus Z\).
	
	We now count the possible marked presentations. For fixed \(s\), each relation vector has at most \((2s+1)^{12}\) choices. Padding the list with zero relations if necessary, there are at most \((2s+1)^{60s}\) possible presentations. Moreover, since \(Z=X\cup Y\), each \(z_i\) belongs to exactly one of \(X\setminus Y\), \(Y\setminus X\) and \(X\cap Y\). Hence there are at most \(3^s\) choices for the pair \((I,J)\). Since \(s\le\min\{2k,8qk\}\), the total number of marked presentations is at most
	\[
	\sum_{1\le s\le\min\{2k,8qk\}}
	3^s(2s+1)^{60s}
	\le\exp\bigl(O(qkL_k)\bigr).
	\]
	
	Finally, every presentation \(P\) arising in this way is isomorphic to \(U_{2,o}(\cC)\) for some admissible pair \((A,B)\). Since \(d_F(\cC)\le d\) and \(|\cD_E|\le M\), it follows from~\eqref{eq:homcountbound} that $\log|\Hom(P,G)|\le dn+C_aDrL_k$. Therefore, combining the two estimates yields
	\[
	\log|\cF|
	\le dn+C_aDrL_k+O(qkL_k),
	\]
	in which $qkL_k\le\sqrt{C_1L_k/t}\,kL_k=\sqrt{C_1}\,\sqrt{kK}\,L_k^{3/2}$. This completes the proof.
\end{proof}

\subsection{Combining the approximation bounds and summation over scales}
Combining Proposition~\ref{prop:hosts} with Lemma~\ref{lem:approx_fourier_host} gives a common family of approximations for all admissible pairs. Comparing the resulting bound with that of Lemma~\ref{lem:approx_sampling}, we obtain the following theorem.
\begin{theorem}[Uniform approximation of difference profiles]\label{thm:profileapproximation}
	There is a family \(\cF\) of real-valued functions on \(G\) such that for every pair \((A,B)\) admissible at scale \(t\) in the sense of~\eqref{eq:admissible}, the difference profile \(R=r_{A,B}\) admits an approximation \(f\in\cF\) satisfying~\eqref{eq:approx}. Moreover,
	\begin{equation}\label{eq:combinedlogcard}
		\log|\cF|
		\le dn+C_{a,b,\eta}
		\bigl[D(rL_k+L_k^4)+\Psi_k(K)\bigr],
	\end{equation}
	where
	\begin{equation}\label{eq:psi}
		\Psi_k(K):=
		\min\left\{K^2L_k^3,\sqrt{kK}\,L_k^{3/2}\right\}.
	\end{equation}
	\begin{proof}
		Apply Proposition~\ref{prop:hosts} to \(\cC=A\cup B\). Then by translation invariance of the difference profile, we may assume that \(A\) and \(B\) are contained in a common host \(W\in\cH\). Taking the union of the families \(\cF(W,t)\) from Lemma~\ref{lem:approx_fourier_host} accordingly over all \(W\in\cH\), we obtain a uniform family satisfying \eqref{eq:approx}. Combining~\eqref{eq:hostcount} and~\eqref{eq:fourierlogcard} gives~\eqref{eq:combinedlogcard} with the first term in~\eqref{eq:psi}, whereas Lemma~\ref{lem:approx_sampling} itself gives the bound with the second term.
	\end{proof}
\end{theorem}

The later arguments compare the approximation cost with the number of differences at the chosen scale. The relevant quantity is therefore
\[
\frac{\Psi_k(K)}{K}
=
\min\left\{
KL_k^3,\sqrt{\frac{k}{K}}\,L_k^{3/2}
\right\}.
\]
The two terms are equal at $K_*:=k^{1/3}/L_k$. For $K>0$, define the normalized cost
\[
\rho_k(K)
:=
\frac{\Psi_k(K)}{Kk^{1/3}L_k^2}
=
\min\left\{
\frac{K}{K_*},
\left(\frac{K_*}{K}\right)^{1/2}
\right\}.
\]
Along dyadic scales, the contributions on either side of $K_*$ are bounded by geometric series.

\begin{lemma}\label{lem:balance}
	Let \(K_0,\ldots,K_m\) be positive numbers satisfying
	\(K_{j+1}=2K_j\) for \(0\le j<m\). Then
	\begin{equation}\label{eq:summable}
		\sum_{j=0}^m\rho_k(K_j)\le C
	\end{equation}
	for some absolute constant \(C\).
	\begin{proof}
		Recall that
		\[
		\rho_k(K)=
		\begin{cases}
			K/K_*, & K\le K_*,\\
			(K_*/K)^{1/2}, & K>K_*.
		\end{cases}
		\]
		Summing separately on either side of \(K_*\), starting
		with the scale closest to \(K_*\), we obtain
		\[
		\sum_{j=0}^m\rho_k(K_j)
		\le
		\sum_{i=0}^{\infty}2^{-i}
		+\sum_{i=0}^{\infty}2^{-i/2}
		=O(1).
		\qedhere
		\]
	\end{proof}
\end{lemma}

We shall use the summability of \(\rho_k(K)\) in two different ways. In Section~\ref{sec:sharp}, it allows us to select a single multiplicity scale at which the approximation cost is sufficiently small relative to the number of popular differences. In Section~\ref{sec:disc}, it enables us to control the total approximation cost over all multiplicity scales.

\section{Sharp Ramsey bounds for homogeneous sets}\label{sec:sharp}
In this section, we prove Theorems~\ref{thm:ramsey} and~\ref{thm:sparse}. The sharp Ramsey estimate follows by finding, inside every large set, a multiplicity scale with many popular differences and a nearly complete difference graph. The profile-approximation theorem then produces a small family of certificates for independence.

For the upper bound, recall that a \(k\)-element set \(A\subseteq G\) is independent in \(\Gamma_p\) if and only if \(S\) contains no nonzero difference of \(A\). In particular, for any \(F\subseteq(A-A)\setminus\{0\}\), we have
\[
\Prob(A\text{ is independent})
\le \Prob(F\cap S=\varnothing)
\le \exp(-\lambda |F|/2),
\]
since each inversion orbit contains at most two elements. We select a subset of $A$ and a multiplicity scale for which Theorem~\ref{thm:profileapproximation} yields such a set $F$ from a small common family. A union bound over this family then gives the upper estimate.

For the lower bound, we use a weighted second-moment argument in which every \(k\)-element set contributes equally in expectation, regardless of the multiplicities of its differences. This argument requires no restriction on the generator rank.

\subsection{A scale for difference-multiplicity reservoir}
Fix \(k\ge2\) and put
\[
J=\lceil\log_2 k\rceil,\qquad
K_j=2^j,\qquad
t_j=\frac{k}{K_j}
\qquad(0\le j\le J).
\]
For a nonempty finite subset \(B\) of an abelian group, let
\[
\cD_j(B):=\{x\ne0:r_B(x)\ge t_j\},
\]
and let \(H_j(B)\) be the simple graph on \(B\) in which distinct vertices \(u,v\) are adjacent if \(u-v\in\cD_j(B)\). This graph is well defined since \(r_B(x)=r_B(-x)\).

Given a \(k\)-element set \(A\), we seek a nonempty subset \(B\subseteq A\) and a multiplicity scale \(t_j\) satisfying two conditions. First, we require \(H_j(B)\) to have minimum degree at least \((1-\delta)k\). Writing \(M=|\cD_j(B)|\) and taking both orientations of every edge of \(H_j(B)\), Lemma~\ref{lem:nearcomplete} then gives
\[
d_F(B)\le\frac{M}{(1-2\delta)k}.
\]
This controls the leading term in~\eqref{eq:combinedlogcard} with the constant needed for the sharp upper bound. Second, we need to control the approximation cost
\[
\Psi_k(K_j)=K_j\rho_k(K_j)\,k^{1/3}L_k^2.
\]
To bound this term by \(O_\delta((M/k)k^{1/3}L_k^2)\), it suffices to have \(M\ge c_\delta kK_j\rho_k(K_j)\).

We notice that, while a dyadic pigeonholing argument would suffice to find a scale containing sufficiently many differences (see, for example, \cite[Lemma~10]{ap}), we additionally require a minimum-degree condition at the same scale. The following minimization argument allows us to obtain both properties simultaneously.

\begin{lemma}[Selection of a multiplicity scale]\label{lem:selection}
	Fix \(0<\delta<1/10\). There exists a constant \(c_\delta>0\) such that, for all sufficiently large \(k\), every \(k\)-element subset \(A\) of an abelian group contains a nonempty subset \(B\) for which, at some index \(0\le j\le J\), the graph \(H_j(B)\) has minimum degree at least \((1-\delta)k\) and \(M=|\cD_j(B)|\) satisfies
	\begin{equation}\label{eq:selectionbalance}
		M\ge(1-\delta)k,
		\qquad
		M\ge c_\delta kK_j\rho_k(K_j).
	\end{equation}
	\begin{proof}
		Our aim is to choose the subset \(B\) and the multiplicity scale \(t_j\) simultaneously. To this end, we construct a function of the subset and the scale whose minimality under the removal of a single vertex gives the minimum-degree condition, and whose minimality under a change of scale gives the required lower bound on the number of popular differences.
		
		\step{Constructing the functional.}
		Set $h:=\delta k/4$. For \(0\le j\le J\), put
		\[
		m_j=\lceil t_j\rceil-1,
		\qquad
		\rho_j=\rho_k(K_j).
		\]
		Thus \(m_J=0\), and a nonzero difference \(x\) belongs to \(\cD_j(\cC)\) if and only if \(r_\cC(x)>m_j\). For \(\cC\subseteq A\), consider the sum of truncated multiplicities
		\[
		T_j(\cC):=\sum_{x\ne0}\min\{r_\cC(x),m_j\}.
		\]
		Equivalently, we have $T_j(\cC)=m_j|\cD_j(\cC)|+\sum_{x\ne0,r_\cC(x)<t_j}r_\cC(x)$. In other words, every difference that is not popular at scale \(t_j\) contributes its full multiplicity, whereas the contribution of each popular difference is truncated at \(m_j\).
		
		This truncation has two useful properties. First, removing a vertex \(u\in\cC\) decreases \(T_j(\cC)\) by at least the number of non-neighbors of \(u\) in \(H_j(\cC)\). Second, increasing the multiplicity threshold from \(t_j\) to \(t_{j-1}=2t_j\) can increase the contribution only of differences belonging to \(\cD_j(\cC)\). Thus the change \(T_{j-1}(\cC)-T_j(\cC)\) can be bounded above in terms of \(|\cD_j(\cC)|\).
		
		Minimizing \(T_j(\cC)\) itself would give no useful information,
		since it vanishes whenever \(\cC=\varnothing\) or \(j=J\). Therefore, we introduce two penalty terms as follows. Lemma~\ref{lem:balance} yields an absolute constant \(C_0\ge1\) such that $\sum_{j=0}^J\rho_j\le C_0$. Define
		\begin{equation}\label{eq:selectionfunctional}
			\Phi(\cC,j):=
			T_j(\cC)
			+h(k-|\cC|)
			+\frac{h^2}{C_0}\sum_{i=1}^j\rho_i.
		\end{equation}
		The penalty in \eqref{eq:selectionfunctional} for removing a vertex is \(h\), which will bound the number of non-neighbors of each remaining vertex. The penalty for passing from scale \(j-1\) to scale \(j\) is proportional to \(\rho_j\), in accordance with the desired lower bound in~\eqref{eq:selectionbalance}. We normalize these penalties so that their sum over all scales is at most \(h^2\), thereby allowing at most \(h\) vertex removals.
		
		Since \(r_\cC(x)=0\) outside the finite set \(\cC-\cC\), the sum defining \(T_j(\cC)\) is finite. Moreover, there are only \(2^k(J+1)\) possible pairs \((\cC,j)\). We may therefore choose \(B\subseteq A\) and \(0\le j\le J\) such that $\Phi(B,j)
		=\min_{\cC\subseteq A,0\le i\le J}\Phi(\cC,i)$. Since \(m_J=0\), we have \(T_J(A)=0\). Comparing the minimum with \(\Phi(A,J)\), we obtain
		\[
		h(k-|B|)
		\le\Phi(B,j)
		\le\Phi(A,J)
		=\frac{h^2}{C_0}\sum_{i=1}^J\rho_i
		\le h^2.
		\]
		Consequently, we have
		\begin{equation}\label{eq:selectedsubsetsize}
			|B|\ge k-h=(1-\delta/4)k>0.
		\end{equation}
		
		\step{The minimum-degree condition.}
		Fix \(u\in B\) and let
		\[
		q_u:=|\{v\in B\setminus\{u\}:r_B(u-v)<t_j\}|
		\]
		be the number of non-neighbors of \(u\) in \(H_j(B)\), excluding \(u\) itself. For each such \(v\), we have \(r_B(u-v)\le m_j\), so removing \(u\) decreases the corresponding truncated multiplicity by at least one. Since these differences are distinct and all other multiplicities are non-increasing, we obtain
		\[
		T_j(B)-T_j(B\setminus\{u\})\ge q_u.
		\]
		On the other hand, by the minimality of \(\Phi(B,j)\),
		\[
		0\le\Phi(B\setminus\{u\},j)-\Phi(B,j)
		=T_j(B\setminus\{u\})-T_j(B)+h.
		\]
		Combining the two estimates yields \(q_u\le h\). It then follows from~\eqref{eq:selectedsubsetsize} that
		\[
		\deg_{H_j(B)}(u)
		=|B|-1-q_u
		\ge k-2h-1
		\ge(1-\delta)k
		\]
		for sufficiently large \(k\). Since the differences from \(u\) to its neighbors are distinct, this also gives $M=|\cD_j(B)|\ge(1-\delta)k$.
		
		\step{The number of popular differences.}
		Suppose that \(j\ge1\). Keeping \(B\) fixed and comparing the minimum with \(\Phi(B,j-1)\), we obtain
		\begin{equation}\label{eq:selectionscalechange}
			T_{j-1}(B)-T_j(B)
			\ge\frac{h^2}{C_0}\rho_j.
		\end{equation}
		For every \(x\ne0\) with \(r_B(x)\le m_j\), the contribution of \(x\) to both truncated sums is \(r_B(x)\). Hence
		\begin{equation*}
			T_{j-1}(B)-T_j(B)
			=\sum_{x\in\cD_j(B)}
			\bigl(\min\{r_B(x),m_{j-1}\}-m_j\bigr)
			\le (m_{j-1}-m_j)M
			\le 2t_jM,
		\end{equation*}
		where the last inequality follows from \(m_{j-1}<t_{j-1}=2t_j\). Combining this with~\eqref{eq:selectionscalechange} yields
		\[
		M\ge\frac{h^2\rho_j}{2C_0t_j}
		=\frac{\delta^2}{32C_0}\,kK_j\rho_k(K_j).
		\]
		If \(j=0\), the same bound follows from \(M\ge(1-\delta)k\), since \(K_0=1\) and \(\rho_k(K_0)\le1\). Thus both bounds in~\eqref{eq:selectionbalance} hold with \(c_\delta=\delta^2/(32C_0)\).
	\end{proof}
\end{lemma}

\subsection{Counting independence certificates}
We call a set $F\subseteq (A-A)\setminus\{0\}$ a \emph{certificate} for $A$ if that $A$ is independent implies $F\cap S=\varnothing$. A single certificate can serve many distinct sets. In the following proposition,  we construct families of certificates in which the number of choices is controlled by a lower bound on $|F|$.

\begin{proposition}\label{prop:sharpcount}
	Fix $0<\delta<1/10$. For all sufficiently large $k$ there are families $\cP_{j,M}$ of subsets of $G\setminus\{0\}$, indexed by integers $0\le j\le\lceil\log_2 k\rceil$ and $(1-\delta)k\le M\le k^2$, with the following properties. Every $F\in\cP_{j,M}$ has size at least $M$. For each $k$-set $A\subseteq G$, there are indices $j,M$, a set $B\subseteq A$ and an $F\in\cP_{j,M}$ with $F\subseteq B-B$. Each such nonempty certificate family satisfies
	\begin{equation}\label{eq:sharplogcard}
		\log|\cP_{j,M}|\le \frac{Mn}{(1-2\delta)k}+ C_\delta\frac{M}{k}\bigl(rL_k+L_k^4+k^{1/3}L_k^2\bigr).
	\end{equation}
	\begin{proof}
		Fix a \(k\)-element set \(A\subseteq G\). By Lemma~\ref{lem:selection}, there exist a nonempty subset \(B\subseteq A\) and an index \(0\le j\le J\) such that \(H_j(B)\) has minimum degree at least \((1-\delta)k\) and \(M=|\cD_j(B)|\) satisfies~\eqref{eq:selectionbalance}. Let \(E\) consist of both orientations of every edge of \(H_j(B)\), that is,
		\[
		E=\{(u,v)\in B\times B:u-v\in\cD_j(B)\}.
		\]
		Then \(\cD_E=\cD_j(B)\), and Lemma~\ref{lem:nearcomplete}
		gives $d_F(B)\le M/(1-2\delta)k$. Moreover, every vertex has multigraph degree at least \(2(1-\delta)k\) in \(E\), and since \(E\) contains every ordered representation of each difference in \(\cD_j(B)\), we have $|E_x|=r_B(x)\ge t_j$ for all $x\in\cD_E$. Thus \((B,B)\) is admissible at scale \(t_j\) in the sense of~\eqref{eq:admissible}, with parameters
		\[
		a=1-\delta,\qquad b=1,\qquad
		d=\frac{M}{(1-2\delta)k}.
		\]
		
		\step{Constructing the certificate families.}
		For each pair of indices \(j,M\) satisfying \eqref{eq:selectionbalance}, let \(\cF_{j,M}\) be the family of approximation functions supplied by Theorem~\ref{thm:profileapproximation} with the above parameters and \(\eta=1/20\). For each \(f\in\cF_{j,M}\), put
		\[
		F(f):=\{x\in G\setminus\{0\}:f(x)\ge t_j/2\},
		\]
		and define
		\[
		\cP_{j,M}:=
		\{F(f):f\in\cF_{j,M},\ |F(f)|\ge M\}.
		\]
		For all other indices, take \(\cP_{j,M}=\varnothing\).
		
		We verify that these families contain a certificate for every \(k\)-element set \(A\). For the subset \(B\) chosen above, admissibility ensures that some \(f\in\cF_{j,M}\) satisfies
		\[
		|f(x)-r_B(x)|\le\eta\max\{t_j,r_B(x)\}
		\qquad(x\ne0).
		\]
		If \(x\in\cD_j(B)\), then \(f(x)\ge(1-\eta)r_B(x)\ge(1-\eta)t_j>t_j/2\). On the other hand, if \(x\notin B-B\), then \(f(x)\le\eta t_j<t_j/2\). Consequently, we have
		\[
		\cD_j(B)\subseteq F(f)\subseteq(B-B)\setminus\{0\}.
		\]
		In particular, \(|F(f)|\ge M\), so \(F(f)\in\cP_{j,M}\) is a certificate for \(A\).
		
		\step{Counting the certificates.}
		Since each approximating function $f$ determines a single certificate $F(f)$, it follows from~\eqref{eq:combinedlogcard} that every nonempty family satisfies
		\begin{align*}
			\log|\cP_{j,M}|
			&\le\log|\cF_{j,M}|\\
			&\le\frac{Mn}{(1-2\delta)k}
			+C_\delta\left[
			\left(1+\frac{M}{k}\right)(rL_k+L_k^4)
			+\Psi_k(K_j)\right].
		\end{align*}
		By the two bounds in~\eqref{eq:selectionbalance}, respectively,
		we have
		\[
		1+\frac{M}{k}\ll_\delta\frac{M}{k},
		\qquad
		\Psi_k(K_j)
		=K_j\rho_k(K_j)\,k^{1/3}L_k^2
		\ll_\delta\frac{M}{k}\,k^{1/3}L_k^2.
		\]
		Substituting these estimates into the preceding inequality yields
		\[
		\log|\cP_{j,M}|
		\le\frac{Mn}{(1-2\delta)k}
		+C_\delta\frac{M}{k}
		\bigl(rL_k+L_k^4+k^{1/3}L_k^2\bigr),
		\]
		which proves~\eqref{eq:sharplogcard}.
	\end{proof}
\end{proposition}

\begin{theorem}[Sharp upper bound]\label{thm:sharpupper}
	Let $\eps>0$ be fixed and $0<p\le1/2$. Set $k=\lceil(2+\eps)n/\lambda\rceil$. If
	\begin{equation}\label{eq:sharpcondition}
		rL_k+L_k^4+k^{1/3}L_k^2=o(n),
	\end{equation}
	then $\Prob\,(\alpha(\Gamma_p)\ge k)=o(1)$.
	\begin{proof}
		Choose \(0<\delta<1/10\) sufficiently small so that $1/(1-2\delta)<1+\eps/4$. Let \(\cP_{j,M}\) be the certificate families supplied by Proposition~\ref{prop:sharpcount}. By~\eqref{eq:sharplogcard} and~\eqref{eq:sharpcondition}, for all sufficiently large \(N\), every nonempty certificate family satisfies
		\[
		\log|\cP_{j,M}|
		\le\frac{Mn}{k}\left(\frac{1}{1-2\delta}+o(1)\right)
		\le\left(1+\frac{\eps}{4}\right)\frac{Mn}{k}.
		\]
		For each \(F\in\cP_{j,M}\), at least \(M/2\) inversion orbits meet \(F\), since \(|F|\ge M\) and each orbit contains at most two elements. Therefore we obtain $\Prob(F\cap S=\varnothing)\le(1-p)^{M/2}=\mathrm{e}^{-\lambda M/2}$. Since \(\lambda k\ge(2+\eps)n\), applying a union bound gives
		\begin{align*}
			\Prob\bigl(F\cap S=\varnothing
			\text{ for some }F\in\cP_{j,M}\bigr)
			&\le|\cP_{j,M}|\,\mathrm{e}^{-\lambda M/2}\\
			&\le\exp\left(
			\left(1+\frac{\eps}{4}\right)\frac{Mn}{k}
			-\frac{\lambda M}{2}\right)\\
			&\le\exp\left(-\frac{\eps Mn}{4k}\right)
			\le N^{-\eps/5},
		\end{align*}
		where the last inequality follows because \(M\ge(1-\delta)k\).
		
		If \(\Gamma_p\) contains an independent \(k\)-element set, then Proposition~\ref{prop:sharpcount} guarantees that some certificate in one of these families is disjoint from \(S\). There are \(O(k^2L_k)\) choices of \((j,M)\), and \eqref{eq:sharpcondition} implies \(k=O(n^3)\). Another union bound therefore yields
		\[
		\Prob\bigl(\alpha(\Gamma_p)\ge k\bigr)
		\le O(k^2L_k)N^{-\eps/5}
		=o(1).
		\qedhere
		\]
	\end{proof}
\end{theorem}

\subsection{A weighted second-moment lower bound}
We now establish the matching lower bound on the independence number, without any restriction on the generator rank. For random Cayley sum graphs, Campos, Dahia and Marciano~\cite[Section~9]{cdm} use a second-moment argument restricted to sets whose unordered pairs determine distinct sums. Here we instead consider all \(k\)-element sets and compensate for repeated differences by assigning each set a weight inversely proportional to its probability of being independent.

For \(A\subseteq G\), let
\[
D_A:=(A-A)\setminus\{0\},
\qquad
\mathcal O_A:=\{O_x:x\in D_A\}
\]
denote its set of nonzero differences and the corresponding set of inversion orbits, respectively. Recall that \(A\) is independent in \(\Gamma_p\) precisely when none of the orbits in \(\mathcal O_A\) is selected. Consequently,
\[
\Prob(A\text{ is independent})
=(1-p)^{|\mathcal O_A|}
=\mathrm{e}^{-\lambda|\mathcal O_A|}.
\]
For two sets \(A,B\), the dependence between their independence events is thus determined by the number of inversion orbits common to \(\mathcal O_A\) and \(\mathcal O_B\).

\begin{theorem}[Sharp lower bound]\label{thm:sharplower}
	Fix \(0<\eps<2\) and let \(0<p\le1/2\). Put $k=\left\lfloor(2-\eps)n/\lambda\right\rfloor$. If
	\begin{equation*}
		\log k=o(n),
	\end{equation*}
	then $\Prob\bigl(\alpha(\Gamma_p)\ge k\bigr)=1-o(1)$.
	\begin{proof}
		Let \(\cA\) be the family of all \(k\)-element subsets of \(G\). For each \(A\in\cA\), let \(I_A\) be the indicator that \(A\) is independent in \(\Gamma_p\), and define
		\[
		X:=\frac{1}{|\cA|}
		\sum_{A\in\cA}\frac{I_A}{\E I_A}.
		\]
		Then \(\E X=1\), and \(X>0\) if and only if \(\alpha(\Gamma_p)\ge k\). It therefore suffices to show that \(\E X^2=1+o(1)\).
		
		For \(A,B\in\cA\), put $J(A,B):=|\mathcal O_A\cap\mathcal O_B|$. Since both sets are independent precisely when none of the orbits in \(\mathcal O_A\cup\mathcal O_B\) is selected, we have
		\[
		\frac{\E[I_AI_B]}{\E I_A\,\E I_B}
		=
		\frac{(1-p)^{|\mathcal O_A\cup\mathcal O_B|}}
		{(1-p)^{|\mathcal O_A|+|\mathcal O_B|}}
		=\mathrm{e}^{\lambda J(A,B)}.
		\]
		Consequently, taking \(A,B\) independently and uniformly from \(\cA\), we obtain
		\begin{equation}\label{eq:overlap}
			\E X^2
			=\E_{A,B}\exp\bigl(\lambda J(A,B)\bigr).
		\end{equation}
		
		Now we fix \(A\in\cA\). For each \(B\in\cA\), consider the simple graph on \(B\) in which distinct vertices \(u,v\) are adjacent if and only if \(u-v\in D_A\). Write
		\begin{equation*}
			d_B(u):=|B\cap(u+D_A)|
		\end{equation*}
		for the degree of \(u\) in this graph. Then, since every inversion orbit in \(\mathcal O_A\cap\mathcal O_B\) is represented by at least one edge, we have $J(A,B)\le\sum_{u\in B}d_B(u)/2$. By Jensen's inequality, this yields
		\[
		\exp\bigl(\lambda J(A,B)\bigr)
		\le
		\exp\left(\frac1k\sum_{u\in B}
		\frac{\lambda k}{2}d_B(u)\right)
		\le
		\frac1k\sum_{u\in B}
		\exp\left(\frac{\lambda k}{2}d_B(u)\right).
		\]
		Thus, choosing \(B\) uniformly from \(\cA\) and then \(u\) uniformly from \(B\), we obtain
		\begin{equation}\label{eq:overlapdegree}
			\E_B\exp\bigl(\lambda J(A,B)\bigr)
			\le\E_{B,u}\exp\left(\frac{\lambda k}{2}d_B(u)\right).
		\end{equation}
		
		Conditional on \(u\), the set \(B\setminus\{u\}\) is a uniform \((k-1)\)-element subset of \(G\setminus\{u\}\). Hence \(d_B(u)\) counts the number of sampled elements belonging to the fixed set \(u+D_A\), which has size \(|D_A|\le k(k-1)\). By Hoeffding's convex comparison theorem for sampling without replacement~\cite[Theorem~4]{hoeffding},
		its exponential moment is bounded above by that of
		\(\Bin(k-1,|D_A|/(N-1))\). Therefore,
		\begin{align*}
			\E_{B,u}\exp\left(\frac{\lambda k}{2}d_B(u)\right)
			&\le
			\left(1+\frac{|D_A|}{N-1}
			\bigl(\mathrm{e}^{\lambda k/2}-1\bigr)\right)^{k-1}\\
			&\le\exp\left(\frac{k^3}{N-1}
			\mathrm{e}^{\lambda k/2}\right)\\
			&\le\exp\left(O\bigl(k^3N^{-\eps/2}\bigr)\right)
			=1+o(1),
		\end{align*}
		where we used \(\lambda k/2\le(1-\eps/2)n\) and
		\(\log k=o(n)\).
		
		The above estimate is uniform in \(A\). Averaging over \(A\) and applying~\eqref{eq:overlap} and~\eqref{eq:overlapdegree} gives \(\E X^2=1+o(1)\). Since \(\E X=1\), applying Chebyshev's inequality yields
		\[
		\Prob\bigl(\alpha(\Gamma_p)<k\bigr)
		=\Prob(X=0)
		\le\E(X-1)^2=o(1).
		\qedhere
		\]
	\end{proof}
\end{theorem}

\subsection{Proofs of the sharp asymptotics}
We now deduce Theorems~\ref{thm:sparse} and~\ref{thm:ramsey} from the preceding upper and lower bounds.
\begin{proof}[Proof of Theorem~\ref{thm:sparse}]
	Fix \(0<\eps<2\) and put
	\[
	k_-=\left\lfloor\frac{(2-\eps)n}{\lambda}\right\rfloor,
	\qquad
	k_+=\left\lceil\frac{(2+\eps)n}{\lambda}\right\rceil.
	\]
	Since \(p\le\lambda\le2p\) for \(0<p\le1/2\), the
	hypothesis~\eqref{eq:sparsehyp} gives
	\[
	k_-\le k_+\ll_\eps\frac np=O(n^3),
	\qquad
	L_{k_+}=O(\log n).
	\]
	In particular, we have \(\log k_-=o(n)\), so Theorem~\ref{thm:sharplower} applies to \(k_-\). To apply Theorem~\ref{thm:sharpupper} to \(k_+\), notice that \(r=o(n/\log n)\) yields $rL_{k_+}+L_{k_+}^4=o(n)$. Moreover, by~\eqref{eq:sparsehyp},
	\[
	\frac{k_+^{1/3}L_{k_+}^2}{n}
	\ll_\eps
	\left(\frac{(\log n)^6}{pn^2}\right)^{1/3}
	=o(1).
	\]
	Thus~\eqref{eq:sharpcondition} holds. Combining the two theorems, we obtain
	\[
	\Prob\bigl(k_-\le\alpha(\Gamma_p)<k_+\bigr)=1-o(1).
	\]
	Since \(\eps>0\) is arbitrary, this proves the result.
\end{proof}

\begin{proof}[Proof of Theorem~\ref{thm:ramsey}]
	Taking \(p=1/2\) in Theorem~\ref{thm:sparse}, we find that
	\[
	\alpha(\Gamma)=(2+o(1))\log_2 N
	\]
	with high probability, since \(\lambda=\log 2\). The same conclusion holds for \(\omega(\Gamma)=\alpha(\overline{\Gamma})\), as
	\(\overline{\Gamma}\) has the same distribution as \(\Gamma\). A union bound then proves both assertions simultaneously.
\end{proof}

\section{Minorants of difference profiles}\label{sec:cores}
The discrepancy problem requires control of the full mass of a difference profile. We process the profile over dyadic multiplicity scales and retain a uniform minorant whose total mass is close to the original mass. For disjoint nonempty sets \(A,B\subseteq G\), writing \(R=r_{A,B}\), we have
\[
e_{\Gamma_p}(A,B)=\sum_{x\in S}R(x).
\]
In this section we construct small families of nonnegative functions \(w\) that approximate \(R\) from below, in the sense that
\[
0\le w(x)\le R(x)\qquad(x\in G),
\]
while retaining almost all of the total mass \(\sum_{x\in G}R(x)=|A||B|\).

To see why a direct concentration argument does not suffice, consider a fixed pair \(A,B\) and recall that its \emph{additive energy} is
\[
E(A,B):=\sum_{x\in G}R(x)^2.
\]
For each inversion orbit \(O\in\mathcal O\), let \(\xi_O\) be the indicator that \(O\) is selected and put \(W_O=\sum_{x\in O}R(x)\). Then
\[
e_{\Gamma_p}(A,B)=\sum_{O\in\mathcal O}W_O\xi_O,
\qquad
\sum_{O\in\mathcal O}W_O^2\le2E(A,B),
\]
where the inequality follows from Cauchy--Schwarz inequality and the fact that \(|O|\le2\). In the uniform model, Hoeffding's inequality~\cite[Theorem~2]{hoeffding} therefore gives
\begin{equation}\label{eq:energy}
	\Prob\left(
	\left|e_\Gamma(A,B)-\frac{|A||B|}{2}\right|
	>\eps |A||B|
	\right)
	\le2\exp\left(
	-\frac{\eps^2|A|^2|B|^2}{E(A,B)}
	\right).
\end{equation}
Suppose that \(|A|=|B|=k\). If \(E(A,B)\le Ck^2\), then the right-hand side of~\eqref{eq:energy} is at most \(2\exp(-\eps^2k^2/C)\). This suffices for a union bound over at most \(N^{2k}\) such pairs when \(k\) is a sufficiently large multiple of \(n\), depending only on \(C\) and \(\eps\). By contrast, if \(A\) and \(B\) are distinct cosets of a subgroup of order \(k\), then \(R\) equals \(k\) on a single coset and vanishes elsewhere. In this case \(E(A,B)=k^3\), and~\eqref{eq:energy} gives only \(2\exp(-\eps^2k)\). Thus, when many differences are repeated, we need a counting argument that exploits the resulting additive structure.

As in Section~\ref{sec:sharp}, we count approximations to the difference profiles rather than the underlying sets. Since Theorem~\ref{thm:lowerdisc} requires only a lower bound on the edge count, it is natural to consider the following one-sided approximations.

\begin{definition}[Minorant]
	Let \(R:G\to\R_{\ge0}\). A function \(w:G\to\R_{\ge0}\) is a \emph{minorant} of \(R\) if
	\[
	w(x)\le R(x)\qquad(x\in G).
	\]
\end{definition}

Every minorant \(w\) of \(R=r_{A,B}\) gives the deterministic lower bound $e_{\Gamma_p}(A,B)=\sum_{x\in S}R(x)\ge\sum_{x\in S}w(x)$. For disjoint \(k\)-element sets \(A,B\), we seek a minorant satisfying
\[
\sum_{x\in G}w(x)\ge(1-\zeta)k^2
\]
for a prescribed \(0<\zeta<1/10\). Since a single multiplicity scale need not account for most of the mass of \(R\), we decompose \(R\) into dyadic layers and approximate each layer from below. At each scale, we restrict \(A\) and \(B\) to suitable subsets so that Theorem~\ref{thm:profileapproximation} applies. The main difficulty is to control the total mass lost over all scales without introducing an additional logarithmic factor.

The resulting families of minorants are given in Proposition~\ref{prop:profile}. In Section~\ref{sec:disc}, we apply concentration inequalities to these families to establish Theorem~\ref{thm:lowerdisc}.

\subsection{Difference-multiplicity reservoir across the scales}
Fix \(k\ge2\) and let \(A,B\subseteq G\) be disjoint \(k\)-element sets. Write \(R=r_{A,B}\) and put
\[
\cT:=\{2^i:0\le i\le\lfloor\log_2 k\rfloor\},
\qquad
M_t:=|\{x\in G:R(x)\ge t\}|
\qquad(t\in\cT).
\]
Recall that \(tM_t\le k^2\), since \(\sum_{x\in G}R(x)=k^2\).

To apply Theorem~\ref{thm:profileapproximation} at each scale \(t\in\cT\), we seek subsets \(A_t\subseteq A\) and \(B_t\subseteq B\) satisfying the minimum-degree and multiplicity conditions in~\eqref{eq:admissible}. The difficulty is that deleting vertices of small degree may reduce the multiplicities of previously popular differences. We therefore process the scales in increasing order, recomputing the multiplicities after each vertex deletion.

\begin{lemma}\label{lem:pruning}
	Fix \(0<\delta<1/4\). For each \(t\in\cT\), there exist subsets \(A_t\subseteq A\) and \(B_t\subseteq B\) such that the following hold.
	\begin{enumerate}[itemsep=5pt]
		\item If \(s,t\in\cT\) and \(s\le t\), then \(A_t\subseteq A_s\) and \(B_t\subseteq B_s\).
		
		\item Either \(A_t=B_t=\varnothing\), or the pair \((A_t,B_t)\) is admissible at scale \(t\) in the sense of~\eqref{eq:admissible}, with parameters
		\[
		a=b=\delta,\qquad M=M_t,\qquad
		d=C_\delta(1+M_t/k).
		\]
	\end{enumerate}
	Moreover, writing \(R_t=r_{A_t,B_t}\), there is an integer-valued function \(Q:G\to\Z_{\ge0}\) satisfying
	\begin{equation}\label{eq:pruningmass}
		0\le Q(x)\le R(x)\qquad(x\in G),
		\qquad
		\sum_{x\in G}Q(x)\ge(1-3\delta)k^2,
	\end{equation}
	such that, simultaneously for all \(t\in\cT\),
	\begin{equation}\label{eq:pruningprofile}
		R_t(x)\ge Q(x)
		\qquad\text{whenever }R(x)\ge t.
	\end{equation}
	\begin{proof}
		We start with \(A, B\) and process the scales \(t\in\cT\) in increasing order, without reinstating deleted vertices. At scale \(t\), call a remaining pair of difference \(x\) \emph{eligible} if
		\[
		R(x)\ge t
		\qquad\text{and}\qquad
		r_{A',B'}(x)\ge\delta t,
		\]
		where \(A',B'\) are the current vertex sets. We repeatedly delete any vertex incident to fewer than \(\delta k\) eligible pairs, and update the multiplicities after each deletion. Denote the surviving sets by \(A_t,B_t\).
		
		These sets are nested by construction. If nonempty, the eligible pairs form a bipartite graph of minimum degree at least \(\delta k\), representing at most \(M_t\) distinct differences, each with multiplicity at least \(\delta t\). Thus Lemma~\ref{lem:dense} gives \(d_F(A_t\cup B_t)\le C_\delta(1+M_t/k)\), proving admissibility.
		
		Let \(Q(x)\) count the pairs of difference \(x\) that survive every scale \(t\le R(x)\). Then it is straightforward to see that \(0\le Q\le R\) and~\eqref{eq:pruningprofile} holds. To bound the total loss, consider the pairs of difference \(x\) removed at scales \(t\le R(x)\). Each vertex deletion removes fewer than \(\delta k\) eligible pairs, accounting for at most \(2\delta k^2\) pairs in total. On the other hand, when an ineligible pair of difference \(x\) is first removed at such a scale, fewer than \(\delta t\le\delta R(x)\) pairs of that difference remain immediately before the deletion. Hence
		\[
		k^2-\sum_{x\in G}Q(x)
		=\sum_{x\in G}\bigl(R(x)-Q(x)\bigr)
		\le2\delta k^2+\delta\sum_{x\in G}R(x)
		=3\delta k^2,
		\]
		which yields the inequality in~\eqref{eq:pruningmass} and completes the proof.
	\end{proof}
\end{lemma}

The important point is that the same function \(Q\) works uniformly at every scale. Thus, the total loss across the layer construction is bounded by the single quantity
\[
\sum_{x\in G}\bigl(R(x)-Q(x)\bigr)\le3\delta k^2.
\]
In the next subsection this uniform lower bound is used to construct minorants of the dyadic layers.

\subsection{Profile minorants of dyadic layers}
We retain the notation of the preceding subsection. To decompose the profile into layers, define
\begin{equation*}
	\phi_t(y):=\min\{y,2t-1\}-\min\{y,t-1\}
	\qquad(t\in\cT,\ y\in\R).
\end{equation*}
For a nonnegative integer \(y\), this counts the integers \(j\in\{1,\ldots,y\}\) satisfying \(t\le j<2t\). We call \(\phi_t\circ R\) the \emph{layer of \(R\) at scale \(t\)}. Each \(\phi_t\) is nondecreasing and vanishes on \((-\infty,t-1]\). By definition, we have
\begin{equation}\label{eq:telescope}
	0\le\phi_t(y)\le t\qquad(y\in\R),
	\qquad
	\sum_{t\in\cT}\phi_t(y)=y
	\qquad(0\le y\le k).
\end{equation}
We also record the following elementary bounds for later use. For \(y\ge1\), we have $\sum_{t\in\cT,t\le y}t\le\sum_{i=0}^{\lfloor\log_2 y\rfloor}2^i=2^{\lfloor\log_2 y\rfloor+1}-1\le2y$. For \(0\le y<1\), the sum is empty. Consequently,
\begin{equation}\label{eq:massbounds}
	\sum_{t\in\cT}tM_t
	=\sum_{x\in G}\sum_{\substack{t\in\cT\\t\le R(x)}}t
	\le2\sum_{x\in G}R(x)=2k^2,
	\qquad
	\sum_{t\in\cT}t\le2k.
\end{equation}

We now construct a minorant for each layer using Theorem~\ref{thm:profileapproximation}. The uniform lower bound \(Q\) supplied by Lemma~\ref{lem:pruning} will allow us to control the total mass retained by these minorants.

\begin{proposition}[Profile minorants]\label{prop:profile}
	Fix \(k\ge2\) and \(0<\zeta<1/10\). For each \(t\in\cT\) and integer \(0\le m\le k^2\), there is a nonempty family \(\cF_{t,m}\) of functions \(G\to[0,t]\) vanishing at zero such that
	\begin{equation}\label{eq:disclogcard}
		\log|\cF_{t,m}|
		\le C_\zeta\left[
		\left(1+\frac{m}{k}\right)
		(n+rL_k+L_k^4)+\Psi_k(k/t)
		\right].
	\end{equation}
	Moreover, for every pair of disjoint \(k\)-element sets \(A,B\subseteq G\), writing \(R=r_{A,B}\) and \(M_t=|\{x\in G:R(x)\ge t\}|\), one can choose \(w_t\in\cF_{t,M_t}\) for each \(t\in\cT\) such that \(w_t\) is a minorant of \(\phi_t\circ R\) and
	\begin{align}
		0\le\sum_{t\in\cT}w_t(x)
		&\le R(x)\qquad(x\in G),\label{eq:minorant}\\
		\sum_{x\in G}\sum_{t\in\cT}w_t(x)
		&\ge(1-\zeta)k^2.\label{eq:massretained}
	\end{align}
	\begin{proof}
		Put \(\delta=\eta=\zeta/6\). We first construct the minorant families. For each \(t,m\), let \(\cA_{t,m}\) be the approximation family supplied by Theorem~\ref{thm:profileapproximation} with parameters
		\[
		a=b=\delta,\qquad M=m,\qquad
		d=C_\delta(1+m/k),
		\]
		where \(C_\delta\) is the constant in Lemma~\ref{lem:pruning}. We may assume that \(\cA_{t,m}\) contains the zero function and that every member vanishes at zero, since~\eqref{eq:approx} imposes no condition there. Define
		\[
		\cF_{t,m}:=
		\{\phi_t\circ g_{t,f}:f\in\cA_{t,m}\},\qquad\text{where}\quad g_{t,f}(x)=\frac{f(x)-\eta t}{1+\eta}.
		\]
		By the definition of $\phi_t$, every member of \(\cF_{t,m}\) vanishes at zero and takes values in \([0,t]\). Since each \(f\) determines a single such function, the bound~\eqref{eq:disclogcard} follows from~\eqref{eq:combinedlogcard}.
		
		We now verify the further properties for $\cF_{t,m}$. Fix disjoint \(k\)-element sets \(A,B\) and apply Lemma~\ref{lem:pruning} to obtain the layered profiles \(R_t=r_{A_t,B_t}\) and the function \(Q\). By admissibility and Theorem~\ref{thm:profileapproximation}, for each \(t\in\cT\) there is an \(f_t\in\cA_{t,M_t}\) satisfying
		\[
		|f_t(x)-R_t(x)|
		\le\eta\max\{t,R_t(x)\}
		\qquad(x\in G),
		\]
		where we take \(f_t=0\) if \(A_t=B_t=\varnothing\). The estimate also holds at zero since \(A_t\) and \(B_t\) are disjoint.
		
		Put \(g_t=g_{t,f_t}\) and \(w_t=\phi_t\circ g_t\in\cF_{t,M_t}\). The key observation is that
		\begin{equation}\label{eq:layercomparison}
			\phi_t\bigl((1-3\eta)Q(x)\bigr)
			\le w_t(x)\le\phi_t(R(x))
			\qquad(t\in\cT,\ x\in G).
		\end{equation}
		Indeed, the upper bound follows from the fact that
		\[
		f_t(x)\le R_t(x)+\eta(t+R_t(x))=(1+\eta)R_t(x)+\eta t,
		\]
		which gives \(g_t(x)\le R_t(x)\le R(x)\), and from the monotonicity of \(\phi_t\). For the lower bound, if \(Q(x)<t\), then \(Q(x)\le t-1\), so the left-hand side of~\eqref{eq:layercomparison} vanishes. Otherwise, we have \(R(x)\ge Q(x)\ge t\) and hence \(R_t(x)\ge Q(x)\) by~\eqref{eq:pruningprofile}. Consequently,
		\[
		g_t(x)
		\ge\frac{(1-\eta)R_t(x)-\eta t}{1+\eta}
		\ge\frac{1-2\eta}{1+\eta}Q(x)
		\ge(1-3\eta)Q(x).
		\]
		Monotonicity of \(\phi_t\) then gives the lower bound.
		
		Now by summing~\eqref{eq:layercomparison} over \(t\) and applying~\eqref{eq:telescope}, we obtain
		\[
		(1-3\eta)Q(x)
		\le\sum_{t\in\cT}w_t(x)
		\le R(x),
		\]
		proving~\eqref{eq:minorant}. Finally, summing over
		\(x\) and using~\eqref{eq:pruningmass} yields
		\[
		\sum_{t\in\cT}\sum_{x\in G}w_t(x)
		\ge(1-3\eta)(1-3\delta)k^2
		\ge(1-\zeta)k^2,
		\]
		where the last inequality follows from our choice of \(\delta\) and \(\eta\). This proves~\eqref{eq:massretained}.
	\end{proof}
\end{proposition}

\section{Edge-distribution bounds and their consequences}\label{sec:disc}
We now prove Theorem~\ref{thm:lowerdisc} using the minorant families constructed in Proposition~\ref{prop:profile}. The minorant families are independent of the random generating set, therefore a uniform concentration estimate over these families yields the edge-distribution theorem and its consequences for sparse independence bounds and sumset extractors.

\subsection{Concentration across multiplicity scales}
We first deduce the following lower-tail concentration for the minorants.
\begin{lemma}\label{lem:concentration}
	Let \(t>0\) and \(w:G\to[0,t]\) satisfy \(w(0)=0\), and put \(W=\sum_{x\in G}w(x)\). For \(0<\theta<1\) and \(u>0\),
	\begin{equation*}
		\Prob\left(
		\sum_{x\in S}w(x)
		<(1-\theta)pW-\frac{3tu}{\theta}
		\right)
		\le2\mathrm{e}^{-u}.
	\end{equation*}
	\begin{proof}
		For each inversion orbit \(O\in\mathcal O\), put \(w_O=\sum_{x\in O}w(x)\), and let \(\xi_O\) indicate whether \(O\) is selected. Then
		\[
		X:=\sum_{x\in S}w(x)=\sum_{O\in\mathcal O}w_O\xi_O,
		\qquad
		\sum_{O\in\mathcal O}w_O=W.
		\]
		Observe that random variables \(w_O(\xi_O-p)\) are independent, mean-zero and bounded in absolute value by \(2t\). Since the summands are independent and \(0\le w_O\le2t\),
		\[
		\operatorname{Var}(X)
		=p(1-p)\sum_{O\in\mathcal O}w_O^2
		\le2pt\sum_{O\in\mathcal O}w_O
		=2ptW.
		\]
		Hence the scalar case of Lemma~\ref{lem:bernstein} gives, except with probability at most \(2\mathrm{e}^{-u}\),
		\[
		pW-X
		\le2\sqrt{ptWu}+\frac43tu
		\le\theta pW+\frac{3tu}{\theta},
		\]
		where the last inequality uses \(2\sqrt{ptWu}\le\theta pW+\theta^{-1}tu\) and \(0<\theta<1\).
	\end{proof}
\end{lemma}

Fix an integer \(2\le k\le N\) and \(0<\zeta<1/10\), and take the families \(\cF_{t,m}\) from Proposition~\ref{prop:profile}. For each \(t\in\cT\) and integer \(0\le m\le k^2\), define
\[
h_{t,m}:=\log\bigl(2|\cF_{t,m}|\bigr)+10n.
\]
Therefore, taking \(u=h_{t,m}\) in Lemma~\ref{lem:concentration} makes the union bound over \(\cF_{t,m}\) at most \(N^{-10}\). The next lemma bounds the total additive error for the weights associated with any pair of disjoint \(k\)-element sets.

\begin{lemma}\label{lem:sumcomplexity}
	For each pair of disjoint \(k\)-element sets \(A,B\subseteq G\), write \(M_t=|\{x\in G:r_{A,B}(x)\ge t\}|\). Then we have
	\begin{equation}\label{eq:sumcomplexity}
		\sum_{t\in\cT}t h_{t,M_t}
		\le C_\zeta k
		\bigl(n+rL_k+k^{1/3}L_k^2\bigr).
	\end{equation}
	\begin{proof}
		By~\eqref{eq:massbounds}, $\sum_{t\in\cT}t(1+M_t/k)=\sum_{t\in\cT}t+\sum_{t\in\cT}tM_t/k\le4k$. Also, by the definition of \(\rho_k\) and Lemma~\ref{lem:balance}, we deduce
		\[
		\sum_{t\in\cT}t\Psi_k(k/t)
		=k^{4/3}L_k^2
		\sum_{t\in\cT}\rho_k(k/t)
		\ll k^{4/3}L_k^2,
		\]
		since the arguments \(k/t\) double when the scales are read in decreasing order. Thus \eqref{eq:disclogcard} and the definition of \(h_{t,m}\) yield
		\[
		\sum_{t\in\cT}t h_{t,M_t}
		\ll_\zeta
		k(n+rL_k+L_k^4)+k^{4/3}L_k^2.
		\]
		Finally, since \(L_k^4\ll k^{1/3}L_k^2\) for \(k\ge2\), this proves~\eqref{eq:sumcomplexity}.
	\end{proof}
\end{lemma}

\begin{proof}[Proof of Theorem~\ref{thm:lowerdisc}]
	It suffices to consider \(0<\eps\le1/4\). Put \(\theta=\zeta=\eps/4\), and use the minorant families $\cF_{t,m}$ and quantities \(h_{t,m}\) defined above. For each \(t,m\), apply Lemma~\ref{lem:concentration} with \(u=h_{t,m}\) to every \(w\in\cF_{t,m}\). The probability that any of these estimates fails is at most
	\[
	2|\cF_{t,m}|\mathrm{e}^{-h_{t,m}}=N^{-10}.
	\]
	There are \((k^2+1)|\cT|\) choices of \(t,m\). Since \(k\le N\), a union bound shows that, with probability \(1-O(N^{-3})\),
	\begin{equation}\label{eq:uniformweightbound}
		\sum_{x\in S}w(x)
		\ge(1-\theta)p\sum_{x\in G}w(x)
		-\frac{3t h_{t,m}}{\theta}
	\end{equation}
	simultaneously for all \(t,m\) and \(w\in\cF_{t,m}\). On this event, we fix any disjoint \(k\)-element sets \(A,B\). Write \(R=r_{A,B}\), and choose \(w_t\in\cF_{t,M_t}\) as in Proposition~\ref{prop:profile}. Summing \eqref{eq:uniformweightbound} over these weights, we obtain
	\begin{align*}
		e_{\Gamma_p}(A,B)
		=\sum_{x\in S}R(x)
		&\ge \sum_{t\in\cT}\sum_{x\in S}w_t(x)
		\tag*{\text{by~\eqref{eq:minorant}}}\\
		&\ge (1-\theta)p\sum_{t\in\cT}\sum_{x\in G}w_t(x)-\frac3\theta\sum_{t\in\cT}t h_{t,M_t}
		\tag*{\text{by~\eqref{eq:uniformweightbound}}}\\
		&\ge (1-\theta)(1-\zeta)pk^2-C'_\eps k\bigl(n+rL_k+k^{1/3}L_k^2\bigr)
		\tag*{\text{by~\eqref{eq:massretained}~and~\eqref{eq:sumcomplexity}}}.
	\end{align*}
	By the hypothesis~\eqref{eq:disccondition}, choosing the constant \(C_\eps\) sufficiently large makes the subtracted term at most \(\eps pk^2/2\). Since \((1-\theta)(1-\zeta)\ge1-\eps/2\), this gives \(e_{\Gamma_p}(A,B)\ge(1-\eps)pk^2\), as required.
\end{proof}

\subsection{Edge distribution and independence bounds}
In this subsection, we present the deductions of Theorem~\ref{thm:distribution} and Corollary~\ref{cor:globalsparse}.
\begin{proof}[Proof of Theorem~\ref{thm:distribution}]
	It suffices to take $0<\eps<1/4$. Put $k=\lceil C(n+r\log(2n))\rceil$ and denote the constant in Theorem~\ref{thm:lowerdisc} for relative error $2\eps$ by $C_{2\eps}$. For each fixed $C\ge1$, we have $k=O_C(n\log(2n))$ since $r\le n/\log 2$. Thus for sufficiently large $N$,
	\[
	L_k\le3\log(2n),\qquad n+rL_k\le3k/C,\qquad k^{1/3}L_k^2=o(k).
	\]
	Choose $C\ge12C_{2\eps}$. The last two estimates give~\eqref{eq:disccondition} at $p=1/2$ for all sufficiently large $N$. Hence Theorem~\ref{thm:lowerdisc} bounds the edge density between every two disjoint $k$-sets from below by $(1-2\eps)/2$. By applying it to the complement we obtain the upper bound $1/2+\eps$. A union bound then preserves the stated probability.
	
	To pass this to larger disjoint sets $A',B'$, choose independent uniform $k$-subsets $A\subseteq A'$ and $B\subseteq B'$ in the fixed graph, where each edge between $A'$ and $B'$ is chosen with probability $k^2/(|A'||B'|)$. Therefore
	\[
	\frac{e_\Gamma(A',B')}{|A'||B'|}=\E_{A,B}\frac{e_\Gamma(A,B)}{k^2},
	\]
	which yields the required estimates.
	
	Finally, if $r\le\sqrt n$ then $r\log(2n)=O(n)$; otherwise $\log(2n)=O(\log(2r))$. The reverse comparison follows from $r\le n/\log 2$. This proves $n+r\log(2n)\asymp n+r\log(2r)$.
\end{proof}

The term $k^{1/3}L_k^2$ in~\eqref{eq:disccondition} comes from balancing the two profile-approximation bounds. To absorb it into $pk$, we require $pk^{2/3}\gg L_k^2$, which yields the contribution $p^{-3/2}L_k^3$ in Corollary~\ref{cor:globalsparse}.

\begin{proof}[Proof of Corollary~\ref{cor:globalsparse}]
Take
\begin{equation}\label{eq:sparsek}
k=\left\lceil C\left(\frac{n+rL_0}{p}+\frac{L_0^3}{p^{3/2}}\right)\right\rceil.
\end{equation}
If $2k>N$, the trivial bound $\alpha(\Gamma_p)\le N<2k$ would suffice. Otherwise we verify~\eqref{eq:disccondition} with $\eps=1/2$. First, since $r\le n/\log 2$ and $n\ge1$ for large $N$, we have
\[
k\le C_1 C(n/p)^{3/2}(1+L_0)^3\qquad(C\ge1)
\]
with $C_1$ absolute. Since $n/p=\mathrm{e}^{L_0}/2$, taking logarithms shows that $L_k\le 3L_0$ for all sufficiently large $N$ once $C$ is fixed. On the other hand,~\eqref{eq:sparsek} gives
\[
pk\ge C(n+rL_0),\qquad pk^{2/3}\ge C^{2/3}L_0^2.
\]
Choosing $C$ sufficiently large makes $n+rL_k$ and $k^{1/3}L_k^2$ each at most $pk/(2C_{1/2})$, where $C_{1/2}$ is the constant in Theorem~\ref{thm:lowerdisc}. With high probability every two disjoint $k$-sets therefore have at least $pk^2/2>0$ edges between them. Splitting an independent $2k$-set into two equal parts would contradict this. Thus $\alpha(\Gamma_p)<2k$, which gives the result.
\end{proof}


\subsection{Sumset extractors}\label{sec:extractors}
Theorem~\ref{thm:distribution} also yields a bound for uniformly random Boolean functions on \(G\), without imposing inversion symmetry. This connects our results with the study of random Cayley sum graphs and sumset extractors.

For a \(G\)-valued random variable \(X\), its \emph{min-entropy} is defined by
\[
H_\infty(X):=-\log_2\max_{x\in G}\Prob(X=x).
\]
A function \(f:G\to\{0,1\}\) is a \emph{sumset extractor} with min-entropy threshold \(h\) and error \(\eps\) if
\[
\left|\Prob(f(X+Y)=1)-\frac12\right|\le\eps
\]
for all independent \(G\)-valued random variables \(X,Y\) with \(H_\infty(X),H_\infty(Y)\ge h\). Replacing \(Y\) by \(-Y\) gives the equivalent formulation with \(X-Y\) in place of \(X+Y\).

\begin{corollary}[Random sumset extractors]\label{cor:extractor}
	For every \(\eps>0\), there exists \(C_\eps>0\) such that, with probability \(1-O(N^{-3})\), a uniformly random function \(f:G\to\{0,1\}\) is a sumset extractor with error \(\eps\) and min-entropy threshold
	\[
	\log_2\bigl(n+r\log(2r)\bigr)+C_\eps.
	\]
	\begin{proof}
		Let \(\widetilde G=G\times C_3\), and let \(\widetilde\Gamma=\Cay(\widetilde G,\widetilde S)\) be the uniform random Cayley graph on
		\(\widetilde G\). Define
		\[
		f(x):=\one_{\widetilde S}((x,1))
		\qquad(x\in G).
		\]
		Since the inversion orbits \(\{(x,1),(-x,2)\}\), where \(x\in G\), are pairwise distinct, \(f\) is a uniformly random Boolean function on \(G\). For arbitrary \(A,B\subseteq G\), the sets \(A\times\{1\}\) and \((-B)\times\{0\}\) are disjoint and satisfy
		\[
		\sum_{a\in A,\,b\in B}f(a+b)
		=e_{\widetilde\Gamma}
		\bigl(A\times\{1\},(-B)\times\{0\}\bigr).
		\]
		Since \(\widetilde G\) has order \(3N\) and generator rank at most \(r+1\), by applying Theorem~\ref{thm:distribution} we have, with probability \(1-O(N^{-3})\),
		\[
		\left|
		\frac{1}{|A||B|}
		\sum_{a\in A,\,b\in B}f(a+b)-\frac12
		\right|\le\eps
		\]
		simultaneously for all \(A,B\subseteq G\) with
		\[
		\min\{|A|,|B|\}\ge
		k:=\left\lceil C'_\eps
		\bigl(n+r\log(2r)\bigr)\right\rceil,
		\]
		for a suitable constant \(C'_\eps\). Choose $C_\eps$ sufficiently large that $2^{C_\eps}\bigl(n+r\log(2r)\bigr)\ge k$. If $k>N$, the stated entropy threshold exceeds $\log_2 N$, so there are no sources satisfying the entropy assumption. We may therefore assume that $k\le N$.
		
		We next show that every probability distribution \(p=(p_x)_{x\in G}\) on \(G\) with point masses at most \(1/k\) is a convex combination of uniform distributions on \(k\)-element subsets of \(G\). If every coordinate of $p$ belongs to \(\{0,1/k\}\), then exactly \(k\) coordinates equal \(1/k\), and the assertion follows. Otherwise, the pigeonhole principle yields at least two of them, say \(p_u\) and \(p_v\), lie strictly between \(0\) and \(1/k\). Consider the distributions obtained by replacing these two coordinates with
		\[
		p_u+s,\qquad p_v-s,
		\]
		and leaving all other coordinates unchanged. The values of \(s\) for which both coordinates remain in \([0,1/k]\) form a closed interval containing zero in its interior. At either endpoint, at least one of the two coordinates belongs to \(\{0,1/k\}\). Thus \(p\) is a convex combination of the two endpoint distributions, each having fewer coordinates strictly between \(0\) and \(1/k\). The assertion follows by induction on the number of such coordinates.
		
		Let \(X,Y\) be independent \(G\)-valued random variables with
		\[
		\min\{H_\infty(X),H_\infty(Y)\}
		\ge\log_2\bigl(n+r\log(2r)\bigr)+C_\eps.
		\]
		Then every point mass of either distribution is at most \(1/k\). By the preceding observation, we may write
		\[
		\Prob(X=x)=\sum_A\alpha_A\frac{\one_A(x)}{k},
		\qquad
		\Prob(Y=y)=\sum_B\beta_B\frac{\one_B(y)}{k},
		\]
		where the sums range over all \(k\)-element subsets of \(G\), and the coefficients are nonnegative with \(\sum_A\alpha_A=\sum_B\beta_B=1\). By independence, we obtain
		\begin{align*}
			\Prob(f(X+Y)=1)
			&=\sum_{x,y\in G}f(x+y)\Prob(X=x)\Prob(Y=y)\\
			&=\sum_{A,B}\alpha_A\beta_B
			\left(\frac{1}{k^2}\sum_{a\in A,\,b\in B}f(a+b)\right).
		\end{align*}
		Since each term in parentheses lies in \([1/2-\eps,1/2+\eps]\), so does their convex combination. This proves the required extractor property.
	\end{proof}
\end{corollary}

The terminology of sumset extractors is used in the study of deterministic randomness extraction. Chattopadhyay and Li \cite{chattopadhyayLi16} introduced sumset sources, which include sums of independent sources, and Chattopadhyay and Liao \cite{chattopadhyayLiao22} later constructed explicit extractors for sums of two independent sources at near-logarithmic min-entropy. The present result concerns a complementary question, namely how well a uniformly random Boolean function extracts one bit from the sum of two independent sources on a finite abelian group.

For the random-function model, Mrazovi\'c \cite{mrazovic2016extractors} proved that a uniformly random function on a finite group has vanishing extraction error when both sources are uniform on sets of size at least $w(N)(\log N)^2$, for any function $w(N)\to\infty$. Mrazovi\'c also exhibited an obstruction at the $\log N\log\log N$ source-set scale on $\F_2^s$, see \cite[Theorem~7]{mrazovic2016extractors}. For finite abelian groups, Konyagin and Shkredov \cite{ks} improved the upper bound, obtaining uniform edge distribution under asymmetric source-size assumptions with $w(N)\log N(\log\log N)^2$ and $w(N)\log N(\log\log N)^{10}$, respectively. Conlon, Fox, Pham and Yepremyan \cite[Section~5]{cfpy} discuss the corresponding extractor interpretation for general finite groups at a threshold of order $\log N(\log\log N)^C$ for an unspecified constant $C$.

Theorem~\ref{thm:distribution} gives a source-size threshold of order $\log N+r\log(2r)$. Since $r\le\log_2 N$, this is $O(\log N)$ whenever $r=O(\log N/\log\log N)$, and $O(\log N\log\log N)$ for arbitrary finite abelian groups. The examples in Section~\ref{sec:rank} show that this order is necessary in the worst case. Equivalently, the min-entropy threshold in Corollary~\ref{cor:extractor} is optimal up to an additive constant in that worst-case sense.

\subsection{Sharpness of the rank and entropy thresholds}\label{sec:rank}
We conclude by showing that the dependence on the generator rank in Theorem~\ref{thm:distribution} and~\eqref{eq:homogeneous} is optimal up to constant factors in general.

Suppose that \(G\) contains a subgroup \(H\cong\F_2^s\). Since every nonzero element of \(H\) forms a singleton inversion orbit, the induced graph \(\Gamma[H]\) has the distribution of the uniform random Cayley graph on \(\F_2^s\). Green~\cite[Proposition~27]{green} showed, by counting subspaces contained in the random generating set together with zero, that this graph has clique number at least \(\tfrac14s\log_2 s\) with high probability as \(s\to\infty\). By complementation, the same holds for its independence number. Consequently, with high probability,
\begin{equation}\label{eq:subspaceobstruction}
	\min\{\omega(\Gamma),\alpha(\Gamma)\}
	\ge\tfrac14s\log_2 s.
\end{equation}

\begin{corollary}\label{cor:rankorder}
	Let \(G=\F_2^s\times C_m\), where \(s\ge1\) and \(m\) is odd. Then, with high probability,
	\[
	\omega(\Gamma),\alpha(\Gamma)
	\asymp n+r\log(2r).
	\]
	\begin{proof}
		Since \(C_2\times C_m\cong C_{2m}\), we have \(r=s\). The upper bounds follow from~\eqref{eq:homogeneous}. For the lower bounds, Theorem~\ref{thm:sharplower} with \(p=1/2\) and complementation yield
		\[
		\min\{\omega(\Gamma),\alpha(\Gamma)\}\gg n
		\]
		with high probability. This suffices when \(s\log(2s)\le n\). Otherwise \(s\to\infty\), and~\eqref{eq:subspaceobstruction} gives the required lower bound.
	\end{proof}
\end{corollary}

For any fixed \(0<\eps<1/2\), splitting a homogeneous set into two nearly equal parts gives disjoint sets of edge density zero or one. Thus the threshold in Theorem~\ref{thm:distribution} is also optimal up to constant factors in general. In particular, the order \(n/\log n\) is the largest generator-rank scale for which the uniform random model guarantees a logarithmic Ramsey bound over all finite abelian groups.

We finally show the corresponding sharpness for uniformly random Boolean functions. Let $f:G\to\{0,1\}$ be uniformly random, and suppose that $G$ contains a subgroup $H\cong\F_2^s$. The restriction of $f$ to $H\setminus\{0\}$ then defines a uniform random Cayley graph on $H$. By Green's result, with high probability this graph has a homogeneous set of size $\gg s\log s$. Splitting that set into two nearly equal parts $U,V$ yields
\[
\min\{|U|,|V|\}\gg s\log s,
\]
and $f$ is constant on $U+V$. Indeed, $u+v=u-v$ in $H$, and $u\ne v$ because the parts are disjoint.

Meanwhile, there is also a logarithmic obstruction for every Boolean function $f:G\to\{0,1\}$. Fix a set $A\subseteq G$ of size $\lfloor\frac12\log_2N\rfloor$. The vectors
\[
(f(a+b))_{a\in A},
\qquad b\in G,
\]
take at most $2^{|A|}$ values. Hence some set $B\subseteq G$ of size at least $N/2^{|A|}$ gives the same vector. Since at least half of the coordinates of this vector have the same value, there is $A'\subseteq A$ with $|A'|\ge|A|/2$ such that $f$ is constant on $A'+B$. Thus both sets can be taken to have size $\gg n$.

For $G=\F_2^s\times C_m$ with $m$ odd, these two obstructions show that, with high probability, a uniformly random Boolean function admits sets $U,V\subseteq G$ satisfying
\[
\min\{|U|,|V|\}\gg n+r\log(2r)
\]
such that $f$ is constant on $U+V$. The logarithmic obstruction applies when $r\log(2r)\le n$. In the remaining case, $r=s\to\infty$ and the elementary abelian subgroup gives the required sets. By taking independent uniform sources on $U$ and $V$, we conclude that, for every fixed $0<\eps<1/2$, the threshold in Corollary~\ref{cor:extractor} is optimal up to an additive constant in the worst case.

\bibliographystyle{amsalpha}
\bibliography{references}
\end{document}